\documentclass[11pt,letterpaper]{article}

\usepackage[margin=1.05in]{geometry}
\usepackage{amsmath,amssymb,amsthm,mathtools}
\usepackage{enumitem,needspace}
\usepackage{microtype}
\usepackage[T1]{fontenc}
\usepackage{lmodern}
\usepackage{tikz,tikz-cd}
\usetikzlibrary{arrows.meta}
\numberwithin{equation}{section}
\usepackage[colorlinks=true,linkcolor=blue!45!black,citecolor=blue!45!black,
urlcolor=blue!45!black,pdftitle={The RSK basis and applications of Rhoades--Skandera theory to representations of p-adic general linear groups},
pdfauthor={Maxim Gurevich and Markus Reibnegger}]{hyperref}

\newcommand{\stcontent}[1]{[#1]}

\setlist[enumerate]{leftmargin=2.1em,itemsep=2pt,topsep=3pt}
\setlist[itemize]{leftmargin=1.7em,itemsep=2pt,topsep=3pt}
\allowdisplaybreaks

\newtheorem{theorem}{Theorem}[section]
\newtheorem{proposition}[theorem]{Proposition}
\newtheorem{lemma}[theorem]{Lemma}
\newtheorem{corollary}[theorem]{Corollary}

\theoremstyle{definition}

\newtheorem{example}{Example}
\theoremstyle{remark}
\newtheorem{remark}[theorem]{Remark}

\newcommand{\ZZ}{\mathbb Z}

\newcommand{\cD}{\mathcal D}
\newcommand{\cM}{\mathcal M}
\newcommand{\cL}{\mathcal L}
\newcommand{\cP}{\mathcal P}
\newcommand{\cQ}{\mathcal Q}
\newcommand{\cS}{\mathcal S}
\newcommand{\cC}{\mathcal C}
\newcommand{\cE}{\mathcal E}
\newcommand{\cNC}{\mathcal{NC}}
\newcommand{\Mult}{\operatorname{Mult}}
\newcommand{\std}{\operatorname{std}}
\newcommand{\RSK}{\operatorname{RSK}}
\newcommand{\TL}{\operatorname{TL}}
\newcommand{\id}{\mathrm e}
\newcommand{\eps}{\varepsilon}
\newcommand{\wh}[1]{\widehat{#1}}
\newcommand{\ml}{\mathfrak{l}}
\newcommand{\m}{\mathfrak{m}}
\newcommand{\soc}{\operatorname{soc}}

\definecolor{rsblue}{RGB}{35,86,124}
\definecolor{rsred}{RGB}{165,65,45}
\newcommand{\rsflat}[2]{%
\begin{tikzpicture}[x=.59cm,y=.62cm,baseline=(current bounding box.center),line cap=round]
 \draw[black!25,thin] (.7,1)--(5.3,1)
   ..controls (6.1,1) and (6.1,-1)..(5.3,-1)--(.7,-1)
   ..controls (-.1,-1) and (-.1,1)..(.7,1);
 \foreach \i in {1,...,5}{\coordinate (b\i) at (\i,1);}
 \foreach \i/\j in {6/5,7/4,8/3,9/2,10/1}{\coordinate (b\i) at (\j,-1);}
 \draw[rsblue,semithick] (1,1)..controls (1,-.05) and (4,-.05)..(4,1);
 \draw[rsblue,semithick] (2,1)..controls (2,.52) and (3,.52)..(3,1);
 \draw[rsblue,semithick] (2,-1)..controls (2,-.48) and (3,-.48)..(3,-1);
 \draw[rsblue,semithick] (4,-1)..controls (4,-.48) and (5,-.48)..(5,-1);
 \draw[rsblue,semithick] (5,1)..controls (5,-.05) and (1,.05)..(1,-1);
 \foreach \i in {1,...,10}{
  \ifnum#2<0\relax\fill (b\i) circle (1.6pt);
  \else\filldraw[fill=white,draw=rsblue,line width=.6pt] (b\i) circle (2pt);\fi}
 \foreach \i in {#1}{\ifx\i\empty\else\fill[rsblue] (b\i) circle (2.1pt);\fi}
 \foreach \i in {1,...,5}{
  \node[above=3pt,font=\scriptsize] at (\i,1) {$\i$};
  \node[below=3pt,font=\scriptsize] at (\i,-1) {$\bar\i$};}
 \ifnum#2=0\relax\draw[rsred,line width=1.1pt] (0,0)--(.25,0);\fi
 \ifnum#2=5\relax\draw[rsred,line width=1.1pt] (5.75,0)--(6,0);\fi
 \ifnum#2>0\relax\ifnum#2<5\relax
  \draw[rsred,line width=1.1pt] ({#2+.5},.88)--({#2+.5},1.12);\fi\fi
 \ifnum#2>5\relax
  \draw[rsred,line width=1.1pt] ({10.5-#2},-.88)--({10.5-#2},-1.12);\fi
\end{tikzpicture}}
\newcommand{\rssquare}[4]{%
\begin{tikzcd}[column sep=2.7em,row sep=2em,ampersand replacement=\&]
 #1 \arrow[r,hook,"{#2}"] \arrow[d,"{#3}"'] \&
 \cL_2(\lambda,\mu) \arrow[d,hook,"\alpha"]\\
 \cD(\lambda,\mu) \arrow[r,hook,"{#4}"'] \& \cE_l
\end{tikzcd}}
\newcommand{\rsmixed}[2]{%
\begin{tikzcd}[column sep=2.4em,row sep=2em,ampersand replacement=\&]
 \cM_{\leq2}(\lambda,\mu) \arrow[r,"{#1}"] \arrow[d,"\TL_{\lambda,\mu}"'] \&
 \cL_2(\lambda,\mu) \arrow[d,hook,"\alpha"]\\
 \cD(\lambda,\mu) \arrow[r,hook,"{#2}"'] \& \cE_l
\end{tikzcd}}
\newcommand{\rsrows}[2]{\begin{matrix}\color{rsblue}#1\\#2\end{matrix}}
\newcommand{\rswiring}[1]{%
\begin{tikzpicture}[x=.5cm,y=.34cm,baseline=(current bounding box.center),line cap=round]
 \foreach \i in {1,...,5}{
  \fill (\i,0) circle (1.5pt) node[above=2pt,font=\scriptsize] {$\i$};
  \fill (\i,-5) circle (1.5pt) node[below=2pt,font=\scriptsize] {$\bar\i$};}
 \foreach \s [count=\d from 0] in {2,3,4,1,2}{
  \pgfmathtruncatemacro{\adj}{\s+1}
  \foreach \i in {1,...,5}{\ifnum\i=\s\relax\else\ifnum\i=\adj\relax\else
   \draw[rsblue,semithick] (\i,-\d)--(\i,{-\d-1});\fi\fi}
  \ifnum#1=0\relax
   \draw[rsblue,semithick] (\s,-\d)--(\adj,{-\d-1}) (\adj,-\d)--(\s,{-\d-1});
  \else
   \draw[rsblue,semithick] (\s,-\d)..controls +(0,-.54) and +(0,-.54)..(\adj,-\d)
    (\s,{-\d-1})..controls +(0,.54) and +(0,.54)..(\adj,{-\d-1});\fi}
\end{tikzpicture}}

\newcommand{\rstab}[4][]{%
 \begin{tikzpicture}[x=.46cm,y=-.46cm,baseline=(current bounding box.center)]
  \def\rsdrawrow##1##2{%
   \foreach \a [count=\i from 0] in {##1}{
    \ifnum\a>#4\relax\else
     \fill[rsblue!17] (\i,##2) rectangle ++(1,1);
    \fi}}
  \rsdrawrow{#2}{0}\rsdrawrow{#3}{1}
  \ifx\relax#1\relax\else
    \foreach \x/\y in {#1}{\fill[rsred!14] (\x,\y) rectangle ++(1,1);}
  \fi
  \def\rslabelrow##1##2{%
   \foreach \a [count=\i from 0] in {##1}{
    \draw[black!63,thin] (\i,##2) rectangle ++(1,1);
    \node[inner sep=0pt,font=\small] at ({\i+.5},{##2+.5}) {$\a$};}}
  \rslabelrow{#2}{0}\rslabelrow{#3}{1}
 \end{tikzpicture}}
\newcommand{\rsladderplot}[4]{%
  \begin{tikzpicture}[x=.40cm,y=-.30cm,baseline=(current bounding box.center),line cap=round]
    \foreach \i in {1,...,#1}{
      \draw[black!14,very thin] (\i,.72)--(\i,{#2+.24});
      \node[above=1pt,font=\scriptsize] at (\i,.70) {$\i$};}
    \foreach \a/\b/\r in {#3}{
      \draw[rsblue,line width=1.15pt] (\a,\r)--(\b,\r);
      \fill[rsblue] (\a,\r) circle (2pt);
      \filldraw[fill=white,draw=rsblue,line width=.8pt] (\b,\r) circle (1.8pt);}
    \foreach \a/\b/\r in {#4}{
      \draw[rsred,line width=1.15pt] (\a,\r)--(\b,\r);
      \filldraw[fill=white,draw=rsred,line width=.8pt] (\a,\r) circle (1.8pt);
      \fill[rsred] (\b,\r) circle (2pt);}
  \end{tikzpicture}}
\newcommand{\rsrim}[1]{%
  \draw[black!28,thin] (.7,1)--({#1+.3},1)
    ..controls ({#1+1.1},1) and ({#1+1.1},-1)..({#1+.3},-1)--(.7,-1)
    ..controls (-.1,-1) and (-.1,1)..cycle;}
\newcommand{\rsboundarymarks}[4]{%
  \foreach \i in {1,...,#1}{
    \filldraw[draw=#4,fill=white,line width=.8pt] (\i,1) circle (2pt);
    \filldraw[draw=#4,fill=#4,line width=.8pt] (\i,-1) circle (2pt);
    \node[above=2pt,font=\scriptsize] at (\i,1) {$\i$};
    \node[below=2pt,font=\scriptsize] at (\i,-1) {$\bar\i$};}
  \foreach \i in {#2}{\filldraw[draw=rsblue,fill=rsblue,line width=.8pt] (\i,1) circle (2pt);}
  \foreach \i in {#3}{\filldraw[draw=rsblue,fill=white,line width=.8pt] (\i,-1) circle (2pt);}}
\newcommand{\rsupperarc}[3]{\draw[rsblue,semithick] (#1,1)..controls +(0,-#3) and +(0,-#3)..(#2,1);}
\newcommand{\rslowerarc}[3]{\draw[rsblue,semithick] (#1,-1)..controls +(0,#3) and +(0,#3)..(#2,-1);}
\newcommand{\rsthrough}[2]{\draw[rsblue,semithick] (#1,1)..controls +(0,-1.05) and +(0,1.05)..(#2,-1);}
\newcommand{\rsfivechords}{%
  \rsupperarc{1}{4}{1.05}\rsupperarc{2}{3}{.48}
  \rslowerarc{2}{3}{.52}\rslowerarc{4}{5}{.52}\rsthrough{5}{1}}

\begin{document}

\title{The RSK basis and applications of Rhoades--Skandera theory to representations of \(p\)-adic general linear groups}
\author{%
  Maxim Gurevich\thanks{%
  Maxim Gurevich was supported by the Israel Science Foundation (ISF) grant No.~2542/25\\
    Faculty of Mathematics, Technion -- Israel Institute of Technology,
    Haifa 3200003, Israel.\\
    \textit{E-mail:} \href{mailto:maxg@technion.ac.il}
    {\nolinkurl{maxg@technion.ac.il}}}%
  \and
  Markus Reibnegger\thanks{%
    Markus Reibnegger was supported by Austrian Science Fund (FWF) grant 10.55776/F1002. \\
    Faculty of Mathematics, University of Vienna,
    Oskar-Morgenstern-Platz 1, 1090 Vienna, Austria.\\
    \textit{E-mail:} \href{mailto:markus.harald.reibnegger@univie.ac.at}
    {\nolinkurl{markus.harald.reibnegger@univie.ac.at}}}%
}

\date{}
\maketitle
\begin{abstract}
We apply the work of Rhoades--Skandera on matrix polynomials to two problems in the representation theory of \(p\)-adic general linear groups.

First, we show that their unitriangularity theorem relating the bitableau and dual canonical bases descends, under a suitable specialization, to the Bernstein--Zelevinsky ring. This proves the conjectures of Gurevich--Lapid on the integral basis of RSK-standard modules and its unitriangular transition to irreducible classes.

Second, we use their expansion of products of complementary minors to express the class of a product of two ladder representations as a sum of irreducible classes indexed by Temperley--Lieb diagrams.

In the saturated case, we obtain a categorical refinement of this expansion. We show that cyclic parenthesis matching singles out, among the diagrams occurring in the expansion, the one corresponding to the irreducible socle of the induced representation. Conversely, we realize the mixed RSK transforms of Fischer--Reibnegger by cutting Temperley--Lieb diagrams at different points along their boundary. This identifies the socle map with a natural common left inverse to the mixed RSK transforms.


\end{abstract}

\section{Introduction}
The Bernstein--Zelevinsky ring $\mathcal R$ is the direct sum, over $n\geq 0$, of the Grothendieck
groups of finite length smooth complex representations of the groups $\mathrm{GL}_n(F)$, where $F$ is a $p$-adic field. Multiplication is given by normalized parabolic
induction. For the problems at hand, it suffices to work on one cuspidal line
$\{\rho|\det|_F^i:i\in\ZZ\}$ at a time, where $\rho$ is irreducible
supercuspidal. Equivalently, we may work with integral modules over
affine Hecke algebras of type $A$ (Section~5.1).

Zelevinsky's classification, a dual form of the Langlands classification, parametrizes
the irreducible $\mathrm{GL}_n(F)$-representations $\pi$ on this line by \emph{multisegments}
$\m=\m_\pi$, that is, finite multisets of integer intervals
\cite[Theorem~6.1]{Zel}, \cite[\S4.1]{GL-RSK}. The standard module
$\zeta(\m)$ attached to $\m$ has a unique irreducible subrepresentation
$Z(\m)\cong\pi$.

In earlier work with Lapid~\cite[Theorem~4.3]{GL-RSK}, the first author
gave another realization of $\pi$ using the Robinson--Schensted--Knuth
transform of the same multisegment $\m_\pi$. Each pair of corresponding
rows of the two tableaux gives a \emph{ladder} multisegment $\ml^\pi_i$.
In our equivalent conventions, one
obtains an embedding of $\pi$ into the \emph{RSK-standard module}
\[
 \pi\ \hookrightarrow\
 \Gamma(\m)=Z(\ml^{\pi}_1)\times\cdots\times Z(\ml^{\pi}_k).
\]
This realization is minimal in the sense that no product of fewer than $k$
ladder representations contains $\pi$ even as a subquotient
\cite[Remark~4.4]{GL-RSK}, \cite[Theorem~1.1]{Gur-decomp}.


Gurevich--Lapid left several conjectures open. One was that $Z(\m)$
is the \emph{socle} of $\Gamma(\m)$, that is, its unique irreducible
subrepresentation. Using quiver Hecke algebras, the first author later
proved this conjecture and showed that $Z(\m)$ occurs with multiplicity
one~\cite[Theorem~7.9]{Gur-JLMS} (see Theorem~\ref{thm:embedding} below). The graded argument
also gave a basis over $\mathbb Q(q)$~\cite[Corollary~7.10]{Gur-JLMS}.
Whether the classes $[\Gamma(\m)]$ form an integral basis of $\mathcal R$
remained open.

Our first result proves the basis conjecture~\cite[Conjecture~6.4]{GL-RSK}
and the unitriangularity predicted in~\cite[Conjecture~6.3]{GL-RSK}.

\begin{theorem}[{Corollary~\ref{cor:GL-conjectures} and Remark~\ref{rem:GL-conventions}}]
The isomorphism classes of RSK-standard representations $[\Gamma(\m)]$, indexed by the multisegments
on the line of $\rho$, form a $\ZZ$-basis of the corresponding Grothendieck subring
$\mathcal R_\rho$. 

The transition to irreducible representations is unitriangular,
with Jordan--H\"older multiplicities given by
\[
 [\Gamma(\mathfrak n)]=[Z(\mathfrak n)]
    +\sum_{\m\prec_{\!\RSK}\mathfrak n}
       a_{\m,\mathfrak n}[Z(\m)],
 \qquad a_{\m,\mathfrak n}\in\ZZ_{\geq0}.
\]
Taking products over distinct cuspidal lines gives a basis of $\mathcal R$.
\end{theorem}

For the usual standard modules $\zeta(\mathfrak n)$, triangularity is
governed by the Bruhat order, while the corresponding Jordan--H\"older
multiplicities are given by values at $1$ of Kazhdan--Lusztig polynomials
for symmetric groups~\cite[(1.1) and Theorem~1.1]{Henderson}.
In our setting, the role of the Bruhat order is curiously substituted by the acyclic
relation $\prec_{\RSK}$ on multisegments arising from \emph{iterated
dominance} on the corresponding RSK bitableaux. 


The problem of determining these multiplicities is also of independent standalone interest. Indeed, in the representation theory of cyclotomic Hecke algebras, the ungraded
Specht decomposition numbers were shown to be
recovered from the $a_{\m,\mathfrak n}$, after the sign twist and
relabelling of~\cite[Theorems~6.5 and~7.7]{Gur-Specht}.




\subsection{Socle of a product of two ladders and Catalan combinatorics}

In general, explicit combinatorial descriptions of the multiplicities
$a_{\m,\mathfrak n}$ remain elusive. For products of two ladder
representations, however, the situation simplifies considerably.
Every product $Z(\ml_1)\times Z(\ml_2)$ of two ladder representations
is multiplicity-free, whether or not it is
RSK-standard~\cite[Theorem~1.2]{Gur-decomp}.
Its constituents admit a combinatorial
description~\cite[Theorem~4.1]{Gur-quantum}, but which of them
occurs as a subrepresentation?


This question reflects the non-semisimplicity of the category. For instance, reversing
the factors preserves the class of the product in the commutative ring
$\mathcal R$, but can change its socle. Lapid--M\'inguez~\cite{LM-ind,LM-binary}
studied the general problem of determining the socle of a product of two
irreducible representations. In particular, they showed that when one factor is a ladder representation,
the socle is irreducible~\cite[Proposition~6.15]{LM-ind}.

Write $\lambda_1\leq\cdots\leq\lambda_l$ and $\mu_1\leq\cdots\leq\mu_l$
for the integer beginnings and ends of the segments in $\ml_1+\ml_2$.
We call the data \emph{saturated} if $\lambda_l\leq\mu_1+1$.
Assume for now that $\lambda_1<\cdots<\lambda_l\leq\mu_1<\cdots<\mu_l$.
Maintaining these fixed beginnings and ends, for a permutation $w\in S_l$, set
\[
 \m(w)=\sum_{i=1}^l[\lambda_i,\mu_{w(i)}],
 \qquad Z_w=Z(\m(w)),
\]
for the multisegment defined by $w$, and its corresponding irreducible representation.

Every constituent of $Z(\ml_1)\times Z(\ml_2)$ is of the form $Z_w$
for some $321$-avoiding permutation $w$~\cite[Corollary~4.13]{Gur-decomp}. The first
author gave a formula for the socle~\cite[Theorem~6.11 and Proposition~6.12]{Gur-quantum},
which a joint work of the second author with
Fischer~\cite[Theorem~4.1]{F-R} recently elucidated.

In \cite{F-R} Fischer--Reibnegger also answered the converse question. For a fixed
$321$-avoiding $w\in S_l$, the ordered pairs of saturated ladders whose product
has socle $Z_w$ are precisely the \emph{mixed RSK transforms} of
$\m(w)$~\cite[Theorem~5.5, Definition~5.10 and Lemma~5.13]{F-R}
(Theorem~\ref{thm:FR-socle}). 

Our second result gives a natural common left inverse to these transforms in terms of non-crossing matchings, as detailed below.

The Temperley--Lieb projection $w\mapsto\TL(w)$ identifies the
set of permutations in $S_l$ that avoid a $321$ pattern with the set $\cNC_l$ of noncrossing
perfect matchings of $2l$ points on a circle, or \emph{Temperley--Lieb
diagrams}, see Example \ref{ex:intro}.

\begin{example}\label{ex:intro}
We illustrate the construction of Section~\ref{sec:tl} for $w=35124\in S_5$.
\[
 \rswiring{0}\ \xrightarrow{\ \text{smooth}\ }\ \rswiring{1}\
 \xrightarrow{\ \text{straighten}\ }\ \rsflat{}{-1}\ =\ \TL(35124).
\]

How does an ordered pair $T=(\ml_1,\ml_2)$ of ladder multisegments determine the
diagram corresponding to the socle of $Z(\ml_1)\times Z(\ml_2)$?

Place the beginnings $\lambda_i$ at the upper vertices $i$ of the circle
and the ends $\mu_j$ at the lower vertices~$\bar j$, both from left to right.
Mark the beginnings of $\ml_1$ and the ends of $\ml_2$ by $+$ (filled)
and the other vertices by $-$ (open). Reading clockwise in the order
$1,\ldots,l,\bar l,\ldots,\bar1$ gives a word $A=\alpha(T)$ in the signs
$+,-$. We also record the partial sums $H_A(r)=A(1)+\cdots+A(r)$.

A matching in $\cNC_l$ is \emph{compatible} with $A$ if each of its
chords joins opposite signs.

\begingroup
\setlength{\abovedisplayskip}{10pt}\setlength{\belowdisplayskip}{11pt}
\newcommand{\signedrim}{\rsboundarymarks{5}{1,2}{3,4}{rsred}}
\newcommand{\introcut}{\draw[rsred,line width=1.15pt] (2.5,-.84)--(2.5,-1.16);}
\[
  \begin{array}{@{}c@{}}
    \rsladderplot{9}{5}{1/7/1,2/8/2}{3/5/3,4/6/4,5/9/5}\\[3pt]
    \text{\footnotesize\color{rsblue}$\ml_1=[1,7]+[2,8]$}\\[-1pt]
    \text{\footnotesize\color{rsred}$\ml_2=[3,5]+[4,6]+[5,9]$}
  \end{array}
  \ \xrightarrow{\ \alpha\ }\
  \begin{tikzpicture}[x=.57cm,y=.60cm,baseline=(current bounding box.center),line cap=round]
    \rsrim{5}\signedrim
    \draw[black!65,-{Stealth[length=4.5pt,width=4pt]}]
      (5.3,1)..controls (5.72,1) and (5.9,.58)..(5.9,.04);
  \end{tikzpicture}
  \qquad
  \begin{tikzpicture}[x=.54cm,y=.53cm,baseline=(current bounding box.center),
                      font=\small,inner sep=0pt]
    \node[anchor=east] at (.16,1) {$r$};
    \node[anchor=east] at (.16,0) {$A(r)$};
    \node[anchor=east] at (.16,-1) {$H_A(r)$};
    \draw[black!30,thin] (-1.64,.50)--(10.5,.50);
    \foreach \i/\lab/\sg/\htx in
      {1/1/+/1,2/2/+/2,3/3/-/1,4/4/-/0,5/5/-/{-1},
       6/{\bar5}/+/0,7/{\bar4}/-/{-1},8/{\bar3}/-/{-2},
       9/{\bar2}/+/{-1},10/{\bar1}/+/0}{
      \node at (\i,1) {$\lab$};
      \node at (\i,0) {$\sg$};
      \ifnum\i=8
        \node[rsred,font=\footnotesize] at (\i,-1) {$\boldsymbol{\htx}$};
      \else
        \node[font=\footnotesize] at (\i,-1) {$\htx$};
      \fi}
  \end{tikzpicture}
\]

The socle corresponds to a particular compatible diagram $\pi(A)$. To construct it, read $+$ as an opening parenthesis and $-$ as a
closing parenthesis. In our example, starting at $1$ would leave the $-$ at~$5$ without a partner. To obtain $\pi(A)$ we thus have to start reading the word $A$ at a different vertex.

Cut the circle just after a vertex where $H_A$ is minimal ($\bar3$ in
our example) and lay out the vertices clockwise from the cut.
Pair each $-$ with the most recent unpaired $+$. Rejoining the ends
of the line gives $\pi(A)$.
\[
  \begin{tikzpicture}[x=.56cm,y=.60cm,baseline=-.55ex,line cap=round]
    \rsrim{5}\signedrim\introcut
    \draw[rsred,-{Stealth[length=4.5pt,width=4pt]}] (2.44,-.65)--(1.74,-.65);
  \end{tikzpicture}
  \ \xrightarrow{\ \text{cut}\ }\
  \begin{tikzpicture}[x=.62cm,y=.49cm,baseline=(current bounding box.center),line cap=round]
   \draw[black!36,thin] (.53,0)--(10.47,0);
   \draw[rsred,line width=1pt] (.53,-.16)--(.53,.16) (10.47,-.16)--(10.47,.16);
   \draw[rsblue,line width=1.1pt] (2,0)..controls +(0,2.13) and +(0,2.13)..(7,0);
   \foreach \a/\b/\h in {1/10/3.05,3/6/1.37,4/5/.61,8/9/.61}
     \draw[rsblue,semithick] (\a,0)..controls +(0,\h) and +(0,\h)..(\b,0);
   \foreach \i/\lab/\col/\open in
       {1/{\bar2}/rsred/1,2/{\bar1}/rsred/1,3/1/rsblue/1,4/2/rsblue/1,
        5/3/rsred/0,6/4/rsred/0,7/5/rsred/0,8/{\bar5}/rsred/1,
        9/{\bar4}/rsblue/0,10/{\bar3}/rsblue/0}{
     \ifnum\open=1
       \filldraw[draw=\col,fill=\col,line width=.8pt] (\i,0) circle (2pt);
       \node[font=\small,inner sep=0pt] at (\i,-.68) {$+$};
     \else
       \filldraw[draw=\col,fill=white,line width=.8pt] (\i,0) circle (2pt);
       \node[font=\small,inner sep=0pt] at (\i,-.68) {$-$};
     \fi
     \node[font=\scriptsize,inner sep=0pt] at (\i,-1.54) {$\lab$};}
  \end{tikzpicture}
  \ \xrightarrow{\ \text{rejoin}\ }\
  \begin{tikzpicture}[x=.56cm,y=.60cm,baseline=-.55ex,line cap=round]
    \rsrim{5}
    \rsupperarc{1}{4}{1.05}\rsupperarc{2}{3}{.48}
    \rslowerarc{2}{3}{.52}\rslowerarc{4}{5}{.52}
    \draw[rsblue,line width=1.1pt] (5,1)..controls +(0,-1.05) and +(0,1.05)..(1,-1);
    \signedrim\introcut
    \node[font=\small,inner sep=0pt] at (3,-2.32) {$\pi(A)=\TL(35124)$};
  \end{tikzpicture}
\]
\endgroup
\end{example}

\begin{theorem}[{Corollary~\ref{cor:ladder-rule} and Theorem~\ref{thm:cyclic-socle}}]\label{thm:intro-socle}
Suppose $\lambda_1<\cdots<\lambda_l\leq\mu_1<\cdots<\mu_l$.\footnote{The
socle rule holds for all saturated data. For equal beginnings or equal ends,
place the entry of $\ml_1$ on the left. Require $w$ to be maximal in its double coset.
Equivalently, $\TL(w)$ must join each pair of equal labels on the same side.
Omit empty segments in $\m(w)$. The constituent rule holds even without
saturation, provided $\lambda_i\leq\mu_{w(i)}+1$ for all $i$.}
The isomorphism classes of irreducible subquotients of the induced representation $Z(\ml_1)\times Z(\ml_2)$ are
given by $Z_w$ for $321$-avoiding permutations $w\in S_l$, such that $\TL(w)$ is compatible with the word $A=\alpha(\ml_1,\ml_2)$.
Each occurs with multiplicity $1$.

The irreducible socle is the unique $Z_w=Z(\m(w))$ for which
\[
                         \TL(w)=\pi(A).
\]
\end{theorem}

\noindent
\begin{minipage}[c]{.735\linewidth}
\setlength{\abovedisplayskip}{6pt}\setlength{\belowdisplayskip}{7pt}
In Example~\ref{ex:intro},
\[
 \soc\bigl(Z(\ml_1)\times Z(\ml_2)\bigr)
 \simeq Z_{35124}=Z([1,7]+[2,9]+[3,5]+[4,6]+[5,8]).
\]
The diagram on the right is also compatible with $A$ and gives
another constituent, $Z_{34125}=Z(\ml_1+\ml_2)$.
\end{minipage}\hfill
\begin{minipage}[c]{.26\linewidth}
 \centering
 \begin{tikzpicture}[x=.59cm,y=.57cm,line cap=round]
   \rsrim{5}
   \rsupperarc{1}{4}{1.05}\rsupperarc{2}{3}{.48}
   \rslowerarc{1}{4}{1.05}\rslowerarc{2}{3}{.48}
   \draw[rsblue,line width=1.1pt] (5,1)--(5,-1);
   \rsboundarymarks{5}{1,2}{3,4}{rsred}
 \end{tikzpicture}\\[-1pt]
 $\TL(34125)$
\end{minipage}
\par

\subsection{Matrix polynomials and the work of Rhoades--Skandera}

Both main results rest on the work of Rhoades--Skandera on matrix
polynomials in \cite{RS-TL,RS-KL,RS-bitableaux}. In the classical bitableau basis of Doubilet, Rota, and
Stein~\cite{Mead,DRS,DKR} for the polynomial ring in the variables $(x_{a,b})_{a,b\in\ZZ}$,
two row-strict semistandard tableaux of the same shape specify a product
of minors, one for each pair of corresponding rows. Using RSK to index
this basis and the dual canonical basis by the same set, Rhoades--Skandera proved that the transition between them is unitriangular for the
iterated dominance order~\cite[Theorem~5.8 and Proposition~5.9]{RS-bitableaux}
(Theorem~\ref{thm:RS-triangular}).

We specialize to $\mathcal R_\rho$ via
\[
 x_{a,b}\longmapsto[Z([a,b])]\quad(a\leq b),\qquad
 x_{a,a-1}\longmapsto 1,\qquad x_{a,b}\longmapsto 0\quad(a>b+1).
\]
The monomial indexed by a multisegment $\m$ maps to the standard class $[\zeta(\m)]$ and the
corresponding specialized dual canonical element to the irreducible class $[Z(\m)]$
(Theorem~\ref{thm:categorification}). The determinantal formula of
Lapid--M\'inguez~\cite[\S5.4, Corollary~13]{LM-det} identifies row minors with
ladder classes. Thus the bitableaux indexed by multisegments map to
the RSK-standard classes $[\Gamma(\m)]$, as observed for saturated data
in~\cite[\S6.3]{GL-RSK}.

In particular, each entry of the transition matrix~\eqref{eq:transition}
is a Jordan--H\"older multiplicity,
\[
 d_{v,w}=[\Gamma(\m(w)):Z_v]\qquad(v,w\in S_l,\ 
       \lambda_1<\cdots<\lambda_l\leq\mu_1<\cdots<\mu_l).
\]
Specialization need not preserve bases. Yet, we show that for fixed endpoint
contents the coefficients $a_{\m,\mathfrak n}$ form a principal submatrix
of $(d_{v,w})$ (Theorem~\ref{thm:three-specialized-bases}).


For a pair of ladders we use Rhoades--Skandera's expansion of a product of
complementary minors. To each Temperley--Lieb diagram, or $A_1$ web~\cite[\S1]{PPR},
they attach an immanant. These are the dual canonical basis elements indexed
by $321$-avoiding permutations~\cite[Proposition~5]{RS-KL}. Specializing the
expansion gives our constituent rule (Theorem~\ref{thm:rs-minors} and
Corollary~\ref{cor:specialized-minors}).

\subsection{Mixed RSK in Temperley--Lieb diagrams}
With the endpoints fixed as in Theorem~\ref{thm:intro-socle}, which ordered
pairs of ladders give a product with socle $Z_w$?





Cut $B=\TL(w)\in\cNC_l$ at any gap on the circle. Reading clockwise
from the cut, mark the first endpoint of each chord $+$ and the second
$-$. Applying $\alpha^{-1}$ to the resulting word gives a pair of ladders.
We show that each such cut gives a mixed RSK transform of $\m(w)$
(Theorem~\ref{thm:mixed-boundary}).

Thus the $l+1$ regions into which $B$ divides the disk index the $l+1$
pairs of ladders whose product has socle $Z_w$~\cite[Theorem~5.5]{F-R}.

For $B=\TL(35124)$ as in Example~\ref{ex:intro}, the cuts marked in each diagram give the pair
$({\color{rsblue}\ml_1},{\color{rsred}\ml_2})$ drawn beneath it. The $3$
shaded regions thus give $3$ of the $6$ pairs with
$\soc\bigl(Z({\color{rsblue}\ml_1})\times Z({\color{rsred}\ml_2})\bigr)
\simeq Z_{35124}$.

\begingroup
\setlength{\abovedisplayskip}{6pt}\setlength{\belowdisplayskip}{6pt}
\newcommand{\introregion}[1]{%
 \begin{tikzpicture}[x=.58cm,y=.61cm,baseline=(current bounding box.center),line cap=round]
   \ifcase#1
     \fill[rsblue!28] (2,-1)..controls +(0,.52) and +(0,.52)..(3,-1)--cycle;
   \or
     \fill[rsblue!16] (5,1)--(5.3,1)..controls (6.1,1) and (6.1,-1)..(5.3,-1)
       --(5,-1)..controls +(0,.52) and +(0,.52)..(4,-1)
       --(3,-1)..controls +(0,.52) and +(0,.52)..(2,-1)
       --(1,-1)..controls +(0,1.05) and +(0,-1.05)..cycle;
   \or
     \fill[rsblue!16] (1,1)--(.7,1)..controls (-.1,1) and (-.1,-1)..(.7,-1)
       --(1,-1)..controls +(0,1.05) and +(0,-1.05)..(5,1)
       --(4,1)..controls +(0,-1.05) and +(0,-1.05)..cycle;
   \fi
   \rsrim{5}\rsfivechords
   \ifcase#1
     \rsboundarymarks{5}{1,2}{3,4}{rsred}
     \draw[rsred,line width=1.1pt] (2.5,-.84)--(2.5,-1.16);
   \or
     \rsboundarymarks{5}{1,2}{2,4}{rsred}
     \draw[rsred,line width=1.1pt] (5.74,0)--(6.06,0)
       (1.5,-.84)--(1.5,-1.16) (3.5,-.84)--(3.5,-1.16);
   \or
     \rsboundarymarks{5}{1,2,5}{1,2,4}{rsred}
     \draw[rsred,line width=1.1pt] (-.06,0)--(.26,0) (4.5,.84)--(4.5,1.16);
   \fi
 \end{tikzpicture}}
\[
 \begin{array}{@{}c@{\qquad\quad}c@{\qquad\quad}c@{}}
 \introregion{0} & \introregion{1} & \introregion{2}\\[5pt]
 \rsladderplot{9}{5}{1/7/1,2/8/2}{3/5/3,4/6/4,5/9/5} &
 \rsladderplot{9}{5}{1/6/1,2/8/2}{3/5/3,4/7/4,5/9/5} &
 \rsladderplot{9}{5}{1/5/1,2/6/2,5/8/3}{3/7/4,4/9/5}
 \end{array}
\]
\endgroup

\subsubsection*{Use of AI} 
We made extensive use of large language models in the course of this work. The research program of applying Rhoades--Skandera theory to the two problems considered here was conceived by the human authors, and the key ideas for the proofs presented in this paper are our own. A notable contribution of ChatGPT was the conjectural description, in the course of our investigation of the socle problem, of the cyclic parenthesis rule of Theorem \ref{thm:intro-socle}. We also benefited from LLM assistance in developing and checking some of the mathematical arguments, as well as in computational experimentation, literature searches, and the preparation and revision of the manuscript. 

We have verified the mathematical arguments and take full responsibility for the contents of the paper.

\subsubsection*{Acknowledgements}
We thank Erez Lapid for pointing us towards the work of Rhoades and Skandera that is crucial for this work and for many interesting and useful discussions.
\section{Matrix-polynomial bases}

We begin by introducing the basic combinatorial objects and setting the notation we will use throughout the article. 
\subsection{Multisets}

Let $\cP=\ZZ_{\geq0}^{(\ZZ)}$ denote the commutative monoid of finitely supported functions
\(\lambda:\ZZ\to\ZZ_{\geq0}\), with pointwise addition. Elements of \(\cP\) may be treated as multisets of integers, with addition viewed as a union with multiplicity.

We use both the multiplicity notation \(\lambda(a)\) and the ordered-list notation
\begin{equation}\label{eq:multiset}
  \lambda=(\lambda _1\leq\cdots\leq\lambda _l),
  \qquad
  \lambda(a)=\#\{r:\lambda_r=a\}.
\end{equation}
We call \(\ell(\lambda):=\sum_{a\in\ZZ}\lambda(a)=l\) the \textit{length} of $\lambda$, and \(\cP_l\) denotes the
set of multisets of length \(l\).  

Further set $\cQ=\bigsqcup_{l\geq0}(\cP_l\times\cP_l)$and define an involution $\lambda\mapsto\lambda^\vee$ on $\cP_l$ by $\lambda^\vee(a) = \lambda(-a)$.

We call \(\lambda\in \cP \) \emph{regular} if \(\lambda(a)\leq 1\) for all
\(a\in\ZZ\), that is, when the multiset $\lambda$ is a set. 
We denote the standard set of length $l$ by
\[
 \stcontent l=\{1,\ldots,l\}\in\cP_l,\qquad [0]=0=\varnothing.
\]

For \(\lambda\in\cP_l\), consider the parabolic subgroup
\[
  S_\lambda=\prod_{a\in\ZZ}S_{I_a(\lambda)}\subseteq S_l,
  \qquad
  I_a(\lambda)=\{1\leq r\leq l:\lambda_r=a\},
\]
where the factors $S_{I_a(\lambda)}\cong S_{\lambda(a)}$ are permutation groups of the consecutive blocks of $\lambda$.

For \((\lambda,\mu)\in\cP_l\times\cP_l\), put
\[
  \cM(\lambda,\mu)=S_{\mu}\backslash S_l/S_{\lambda}.
\]
Every double coset \(w\in\cM(\lambda,\mu)\) contains a unique element
\(\widetilde w\in S_l\) of maximal Coxeter length.

Such a double coset \(w\) can be represented by a matrix
\begin{equation}\label{eq:matrix}
 m_{a,b}(w)=\#\{i:\lambda_i=a,\ \mu_{\widetilde w(i)}=b\}\;, \;a,b\in \ZZ\;,
\end{equation}
whose row and column sums are \(\lambda\) and \(\mu\).

Matrix addition then equips $\cM = \sqcup_{(\lambda,\mu)\in \cQ} \cM(\lambda,\mu)$ with a $\cQ$-graded monoid structure that we write additively.

Let $w_0(r)=l+1-r$ be the longest permutation in $S_l$. The map
\[
w\in \cM(\lambda,\mu)\,\mapsto\, w^\vee:= w_0ww_0\in \cM(\lambda^\vee,\mu^\vee)
\]
is a well-defined bijection.

The inversion $w\mapsto w^{-1}$ gives a bijection from
$\cM(\lambda,\mu)$ to $\cM(\mu,\lambda)$, which is simply transposition on the corresponding matrices,
$m_{a,b}(w^{-1})=m_{b,a}(w)$.

\subsection{Orders}
We denote the Bruhat order on \(S_l\) by \(\leq\).

We will also use the
iterated dominance order of Rhoades--Skandera \cite{RS-bitableaux}.  For \(w\in S_l\) and
\(1\leq p,r\leq l\), let \(\eta_{p,r}(w)\) be the largest cardinality
of a subsequence of \(w(1)\cdots w(r)\) which is a union of at most
\(p\) decreasing subsequences.  Equivalently,
\begin{align*}
 \eta_{p,r}(w)&=\max\bigl\{|A|:A\subseteq\{1,\ldots,r\},
       \text{ no }a_1<\cdots<a_{p+1}\text{ in }A
       \text{ satisfy }w(a_1)<\cdots<w(a_{p+1})\bigr\}.
\end{align*}

Set
\begin{equation}\label{eq:iteration}
 u\preccurlyeq_I v
 \quad\Longleftrightarrow\quad
 \begin{cases}
  \eta_{p,r}(u)\leq\eta_{p,r}(v),\\
  \eta_{p,r}(u^{-1})\leq\eta_{p,r}(v^{-1})
 \end{cases}
 \quad\text{for all }1\leq p,r\leq l.
\end{equation}

This is the partial order of \cite[Proposition~5.6]{RS-bitableaux}.
We give an equivalent description of this order on tableaux after \eqref{eq:order-pullback}.

\subsection{Tableaux and RSK}

\subsubsection{Regular decompositions}

For $\lambda\in \cP_l$, let
\[
\cL_k(\lambda) = \{\boldsymbol \rho=(\rho^1,\ldots,\rho^k) : \lambda=\rho^1+\ldots+\rho^k\,,\; \rho^i\in \cP \;\mbox{regular},\,\forall i\}\;,\qquad \cL(\lambda) = \bigsqcup_{k\geq0}\cL_k(\lambda)
\]
denote the sets of \textit{regular decompositions} of $\lambda$. We write \(k=k(\boldsymbol\rho)\) whenever $\boldsymbol\rho\in \cL_k(\lambda)$.

Clearly, for $\boldsymbol \rho=(\rho^1,\ldots,\rho^k)\in \cL(\lambda)$, we have $\boldsymbol\rho^\vee:=\left((\rho^k)^\vee,\ldots,(\rho^1)^\vee\right)\in \cL(\lambda^\vee)$.

Let $\widetilde{\cL}_k(\lambda)=\{(\rho^1,\ldots,\rho^k)\in\cP^k:\sum_i\rho^i=\lambda\}$
and $\widetilde{\cL}(\lambda)=\bigsqcup_{k\geq0}\widetilde{\cL}_k(\lambda)$ denote the sets of not-necessarily regular decompositions.
Clearly $\cL_k(\lambda)\subseteq\widetilde{\cL}_k(\lambda)$.
The union $\bigsqcup_{\lambda\in\cP}\widetilde{\cL}_k(\lambda)=\cP^k$ has a monoid structure by component-wise addition. This operation maps $\widetilde{\cL}_k(\lambda_1)\times \widetilde{\cL}_k(\lambda_2)$ to $\widetilde{\cL}_k(\lambda_1+\lambda_2)$ .

An \emph{\(l\)-partition} is a regular decomposition
\(\boldsymbol\nu=(\nu^1,\ldots,\nu^k)\in \cL(\stcontent l)\). An \(l\)-partition \(\boldsymbol{\nu}\) determines a \emph{coloring function} \(c_{\boldsymbol\nu}:\{1,\ldots,l\}\to\{1,\ldots,k\}\) by setting
\[
 c_{\boldsymbol\nu}(r)=i\quad\Longleftrightarrow\quad \nu^i(r)=1.
\]
For \(\lambda\in\cP_l\), the $l$-partition \(\boldsymbol\nu\) is
\emph{\(\lambda\)-admissible} if
\[
 c_{\boldsymbol\nu}(r)<c_{\boldsymbol\nu}(r+1)
 \quad\text{whenever }\lambda_r=\lambda_{r+1}.
\]

A decomposition \(\boldsymbol\rho=(\rho^1,\ldots,\rho^k)\in \widetilde{\cL}(\lambda)\) is
\emph{adapted} to an $\ell(\lambda)$-partition \(\boldsymbol\nu\) if
\begin{equation}\label{eq:adapted}
 \rho^i(a)=\#\{r\in I_a(\lambda)\,:\, c_{\boldsymbol\nu}(r)=i\}
 \quad(a\in\ZZ,\ 1\leq i\leq k).
\end{equation}
For fixed \(\lambda\) and \(\boldsymbol\nu\), \eqref{eq:adapted} determines $\boldsymbol \rho$ uniquely.  Conversely, a regular decomposition \(\boldsymbol\rho\in\cL(\lambda)\) determines a unique \(\lambda\)-admissible
\(\ell(\lambda)\)-partition \(\std(\boldsymbol\rho)\) to which it is adapted. We call it the \emph{standardization} of $\boldsymbol\rho$.

For a pair of multisets $\lambda,\mu\in \cP_l$, we write
\[
\cL_k(\lambda,\mu) = \left\{ \left((\rho^1,\ldots,\rho^k),(\sigma^1,\ldots,\sigma^k)\right)\in \cL_k(\lambda)\times \cL_k(\mu)\,:\, \ell(\rho^i) = \ell(\sigma^i)\,,\forall i  \right\}\;,
\]
\[
\cL(\lambda,\mu) = \bigsqcup_{k\geq0}\cL_k(\lambda,\mu)\;,
\]
and often write an element $T= \left((\rho^1,\sigma^1),\ldots,(\rho^k,\sigma^k)\right)\in \cL(\lambda,\mu)$ as a tuple of pairs of regular multisets of equal lengths.

We write $T^t$ for the result of interchanging the two components,
so that $T\mapsto T^t$ takes $\cL_k(\lambda,\mu)$ to $\cL_k(\mu,\lambda)$.

\subsubsection{Semistandard tableaux}

We realize a \emph{semistandard tableau of content \(\lambda\in \cP\)} as a sequence
of its rows $\boldsymbol\rho=(\rho^1,\ldots,\rho^k)\in \cL(\lambda)$,
with the conditions \(\ell(\rho^1)\geq\cdots\geq\ell(\rho^k)>0\), and,
\begin{equation}\label{eq:tableau}
 \rho^{r-1}_s\leq \rho^r_s
 \quad(2\leq r\leq k,\ 1\leq s\leq\ell(\rho^r)).
\end{equation}
Thus our semistandard tableaux are row-strict and column-weak and so are transpose to the classical definition of semistandard tableaux.  Let \(\cS(\lambda)\subset\cL(\lambda)\)
be the set of these tableaux (including the empty tableau when $\lambda=0$).

For $\lambda\in \cP_l$ and \(\boldsymbol\rho\in\cS(\lambda)\), we have $\std(\boldsymbol\rho)\in\cS(\stcontent l)$.

Explicitly, $\std(\boldsymbol\rho)$ is obtained as follows. For each \(a\in\ZZ\), list the occurrences of \(a\) in
increasing order of their row number and replace them, in that order,
by the consecutive indices in \(I_a(\lambda)\).

We write
\[
\cS^\vee(\lambda)= \left\{\boldsymbol\rho\in \cL(\lambda)\,:\, \boldsymbol\rho^\vee\in \cS\left(\lambda^\vee\right)\right\}
\]
for the set of \emph{inverted semistandard tableaux of content \(\lambda\in \cP\)}.

For $\lambda,\mu\in \cP_l$, we let
\[
\cS(\lambda,\mu) = (\cS(\lambda)\times\cS(\mu))\cap \cL(\lambda,\mu)\;,\;\cS^\vee(\lambda,\mu) = (\cS^\vee(\lambda)\times\cS^\vee(\mu))\cap \cL(\lambda,\mu)
\]
be the corresponding sets of \emph{bitableaux}.
\subsubsection{RSK transform}

We use the row-strict version of the Robinson--Schensted--Knuth
correspondence
\begin{equation}\label{eq:rsk}
 \RSK_{\lambda,\mu}:\cM(\lambda,\mu)\xrightarrow{\sim}\cS(\lambda,\mu),
 \qquad w\longmapsto (Q(w),P(w)).
\end{equation}
To fix conventions, form a two-line array with $m_{a,b}(w)$ copies
of $\binom{a}{b}$ for each entry of \eqref{eq:matrix}. Read it from
left to right in weakly increasing order of $a$ and, for fixed $a$, in
weakly decreasing order of $b$. Successive row insertion of the lower line, where $x$ bumps the leftmost entry $\geq x$ to the next row, yields the tableau
$P(w)$, while recording the upper line produces the tableau $Q(w)$. Thus we list the recording tableau first,
with content $\lambda$, and the insertion tableau second, with content
$\mu$. This is the bijection of \cite[Definition~2.7 and Lemma~3.5]{Rosso}
applied to the transpose of our matrix, with the two output tableaux
interchanged. For permutations this is ordinary row insertion of
$w(1)\cdots w(l)$ \cite[Ch.~4]{Ful}.

We recall two properties of these RSK maps. First, standardization of the two
tableaux commutes with RSK \cite[Remark~3.8 and Lemma~3.9]{Rosso},
\begin{equation}\label{eq:standardize-rsk}
 \std(\RSK_{\lambda,\mu}(w))=\RSK_{\stcontent l,\stcontent l}(\widetilde w).
\end{equation}
Indeed, the standardization of the array numbers equal letters from
left to right in the upper line and from right to left in the lower
line, giving the maximal representative of the double coset. Secondly, the well-known symmetry theorem for RSK gives
\begin{equation}\label{eq:rsk-transpose}
 \RSK_{\lambda,\mu}(w)^t=\RSK_{\mu,\lambda}(w^{-1}).
\end{equation}
Here one can apply \cite[Theorem~7.13.1]{Stanley} to permutation
matrices and use \eqref{eq:standardize-rsk}, since
$\widetilde{w^{-1}}=(\widetilde w)^{-1}$ and standardization is
injective at fixed content.

\subsubsection{Iterated dominance}
We transport \eqref{eq:iteration} to double cosets and bitableaux by setting
\begin{equation}\label{eq:order-pullback}
 \begin{aligned}
 u\preccurlyeq_I v\text{ in }\cM(\lambda,\mu)
   &\ \Longleftrightarrow\ \widetilde u\preccurlyeq_I\widetilde v,\\
 T\preccurlyeq_I U\text{ in }\cS(\lambda,\mu)
   &\ \Longleftrightarrow\
   \RSK_{\lambda,\mu}^{-1}(T)\preccurlyeq_I\RSK_{\lambda,\mu}^{-1}(U).
 \end{aligned}
\end{equation}
This order can be read directly from the two tableaux. For a tableau
$X$ let $X_{\leq r}$ be the subtableau of its boxes with entries at most $r$
and let $c_p(X)$ count the boxes in its first $p$ columns. Then
\[
 (Q,P)\preccurlyeq_I (Q',P')
 \quad\Longleftrightarrow\quad
 \begin{cases}
 c_p(Q_{\leq r})\leq c_p(Q'_{\leq r}),\\
 c_p(P_{\leq r})\leq c_p(P'_{\leq r})
 \end{cases}
 \qquad(p\geq1,\ r\in\ZZ).
\]
In other words, at each cutoff the shape on the left dominates the
shape on the right in the usual row dominance order.

For $u\in S_l$, the boxes created by the first $r$ insertions form
$Q(u)_{\leq r}$. Greene's theorem \cite{Greene},
\cite[Theorem~A1.1.1]{Stanley}, applied to the prefix
$u(1)\cdots u(r)$, therefore gives
\[
 \eta_{p,r}(u)=c_p(Q(u)_{\leq r}),\qquad
 \eta_{p,r}(u^{-1})=c_p(P(u)_{\leq r}),
\]
where the second equality uses \eqref{eq:rsk-transpose}.
These are the comparisons in \cite[Proposition~5.6]{RS-bitableaux}.


\Needspace{9\baselineskip}
\begin{example}\label{ex:dominance}
For $\lambda=(1,2,2,3,4)$ and $\mu=[5]$, let $u,v$ correspond to
the arrays with lower lines $13254$ and $35124$, respectively.
Their insertion tableaux coincide. We shade the boxes of
$Q(u)_{\leq3}$ and $Q(v)_{\leq3}$.
\setlength{\abovedisplayshortskip}{7pt}
\[
 \begin{array}{c@{\qquad\quad}c@{\qquad\quad}c}
 Q(u)=\rstab{1,2,3}{2,4}{3}
 &Q(v)=\rstab{1,2,4}{2,3}{3}
 &P(u)=P(v)=\rstab{1,2,4}{3,5}{0}
 \end{array}
\]
The recording shapes agree at every cutoff except $r=3$, where
they are $(3,1)$ and $(2,2)$. Thus $u\preccurlyeq_I v$.
\end{example}

\subsubsection{Inverted RSK}
We set
\[
 \RSK_{\lambda,\mu}^\vee:\cM(\lambda,\mu)
   \xrightarrow{\sim}\cS^\vee(\lambda,\mu),
 \qquad w\longmapsto (\RSK_{\lambda^\vee,\mu^\vee}(w^\vee))^\vee,
\]
and call this the \emph{inverted} RSK transform. We omit the subscripts on either transform
when the contents are understood.

\subsection{Three bases of polynomial rings}

Let
\[
 A'=\ZZ[x_a]_{a\in\ZZ},
 \qquad
 A=\ZZ[x_{a,b}]_{a,b\in\ZZ}
\]
be polynomial rings and define quotient maps \(b,e:A\to A'\) by \(b(x_{a,b})=x_a\) and
\(e(x_{a,b})=x_b\).  

The ring $A$ has the \(\cQ\)-grading
\[
 A=\bigoplus_{(\lambda,\mu)\in\cQ}A_{\lambda,\mu},
\]
where
\[
 A_{\lambda,\mu}
 =\operatorname{span}_{\ZZ}\{m:m\text{ a monomial},\ b(m)=x^\lambda,\ e(m)=x^\mu\},
 \qquad x^\lambda=\prod_{a\in \ZZ} x_a^{\lambda(a)}.
\]
For \(w\in\cM(\lambda,\mu)\), set
\begin{equation}\label{eq:monomial}
 x(w)=x(\lambda,\mu,w)=\prod_{i=1}^l x_{\lambda_i,\mu_{\widetilde{w}(i)}}\in A_{\lambda,\mu},
\end{equation}

These enumerate all monomials in $A_{\lambda,\mu}$ and so form a \(\ZZ\)-basis of
\(A_{\lambda,\mu}\).


Put
\[
 A^{(l)}:=A_{\stcontent l,\stcontent l}
 =\operatorname{span}_{\ZZ}\{x(w):w\in S_l\},
\]
where $x(w)=\prod_{i=1}^l x_{i,w(i)}$ for $w\in S_l$.

There is a surjective $\ZZ$-linear map
\begin{equation}\label{eq:relabel}
 \varphi_{\lambda,\mu}:A^{(l)}\longrightarrow A_{\lambda,\mu},
 \qquad x(w)\longmapsto x(\lambda,\mu,\overline w),
\end{equation}
where \(\overline w\) is the double coset of \(w\).  If
\(\alpha,\beta\in\cP_l\) are regular, then
\(\varphi_{\alpha,\beta}\) is an isomorphism.  We write
\begin{equation}\label{eq:relabel-regular}
 \varphi_{\alpha,\beta}^{\lambda,\mu}
 =\varphi_{\lambda,\mu}\varphi_{\alpha,\beta}^{-1}
 :A_{\alpha,\beta}\longrightarrow A_{\lambda,\mu}.
\end{equation}

This relabelling commutes with products on disjoint row and column sets.

\begin{lemma}\label{lem:multiplicative}
Let \(\boldsymbol\rho=(\rho^1,\ldots,\rho^k)\) and
\(\boldsymbol\nu=(\nu^1,\ldots,\nu^k)\) with $(\boldsymbol{\rho}, \boldsymbol{\nu})\in \cL_k(\stcontent l,\stcontent l)$ be a pair of \(l\)-partitions.

For \(\lambda,\mu\in\cP_l\), let
\((\lambda^1,\ldots,\lambda^k)\in \widetilde{\cL}(\lambda)\) and \((\mu^1,\ldots,\mu^k)\in \widetilde{\cL}(\mu)\) be the
decompositions adapted to \(\boldsymbol\rho\) and
\(\boldsymbol\nu\), respectively.  Then
\begin{equation}\label{eq:multiplicative}
 \varphi_{\lambda,\mu}(y_1\cdots y_k)
 =\prod_{r=1}^k
   \varphi_{\rho^r,\nu^r}^{\lambda^r,\mu^r}(y_r)
\end{equation}
for all \(y_r\in A_{\rho^r,\nu^r}\).
\end{lemma}

\begin{proof}
It suffices to take the $y_r$ to be monomials. Both sides replace every
row index $i$ by $\lambda_i$ and every column index $j$ by $\mu_j$.
\end{proof}

Write $\eps(w)=(-1)^{\ell(w)}$. Let \(P_{u,v}(q)\in\ZZ[q]\) be the Kazhdan--Lusztig polynomial associated with a pair of permutations $u,v\in S_l$.  For \(v\in S_l\),
put
\begin{equation}\label{eq:kl-basis}
 C_v=\eps(v)\sum_{w\in S_l}\eps(w)
 P_{w_0w,w_0v}(1)x(w)\in A^{(l)}.
\end{equation}
Using the inversion formula for Kazhdan--Lusztig polynomials, see for example \cite[(3.2)]{RS-bitableaux}, gives the equivalent expansion
\begin{equation}\label{eq:kl-inverse}
 x(v)=\sum_{w\in S_l}P_{v,w}(1)C_w.
\end{equation}
For \(w\in\cM(\lambda,\mu)\), define
\[
C(w)= C(\lambda,\mu,w)=\varphi_{\lambda,\mu}(C_{\widetilde w})\in A_{\lambda,\mu}.
\]

\begin{proposition}[{Skandera \cite[Theorem~2.1]{Ska}}]\label{prop:canonical}
For every \((\lambda,\mu)\in\cP_l\times\cP_l\), the elements
\[
 \{C(\lambda,\mu,w):w\in\cM(\lambda,\mu)\}
\]
form the dual canonical \(\ZZ\)-basis of \(A_{\lambda,\mu}\).
Moreover, \(\varphi_{\lambda,\mu}(C_v)=0\) if \(v\in S_l\) is not the
maximal element of \(S_{\mu}vS_{\lambda}\).
\end{proposition}

\begin{remark}\label{rem:determinant}
For regular \(\alpha,\beta\in\cP_r\), we have $\id\in \cM(\alpha,\beta)$ and
\begin{equation}\label{eq:minor}
 C(\alpha,\beta,\id)
   =\det(x_{\alpha_i,\beta_j})_{i,j=1}^r.
\end{equation}
For arbitrary $\alpha,\beta$, $\varphi_{\alpha,\beta}(C_{\id})$ still equals the determinant, which vanishes outside the regular case.
\end{remark}

For any pair of regular decompositions \(T=(\lambda^r,\mu^r)_{r=1}^k\in\cL(\lambda,\mu)\), set
\begin{equation}\label{eq:row-product}
R(T)= R(\lambda,\mu,T)
 =\prod_{r=1}^k C(\lambda^r,\mu^r,\id) \in A_{\lambda,\mu}.
\end{equation}
Thus \eqref{eq:row-product} is the product of the minors attached to the rows of
the bitableau.  For \(w\in S_l\), write
\(R_w=R(\RSK_{\stcontent l,\stcontent l}(w))\), and for a double coset
put
\[
 R(w)=R(\lambda,\mu,w)=\varphi_{\lambda,\mu}(R_{\widetilde w}).
\]

\begin{proposition}\label{prop:bitableau}
For \(w\in\cM(\lambda,\mu)\),
\begin{equation}\label{eq:row-standardize}
 R(\lambda,\mu,w)=R(\RSK_{\lambda,\mu}(w)) \in A_{\lambda,\mu}.
\end{equation}
The elements in \eqref{eq:row-standardize}, indexed by \(\cM(\lambda,\mu)\), form a
\(\ZZ\)-basis of \(A_{\lambda,\mu}\).
\end{proposition}

\begin{proof}
By \eqref{eq:standardize-rsk} the left hand side of
\eqref{eq:row-standardize} is $\varphi_{\lambda,\mu}(R(\std(\RSK_{\lambda,\mu}(w))))$.
Applying Lemma~\ref{lem:multiplicative} to the row minors \eqref{eq:minor}
gives the right hand side. Mead proved the basis assertion \cite[Theorems~1 and~2]{Mead}.
It also follows from the straightening law of Doubilet, Rota and Stein
\cite[\S8, Theorems~1 and~3]{DRS}, developed by D\'esarm\'enien, Kung and Rota \cite{DKR}.
The formulation used here is \cite[Theorem~2.1]{RS-bitableaux}.
\end{proof}

Write
\begin{equation}\label{eq:transition}
 R_w=\sum_{v\in S_l}d_{v,w}C_v
\end{equation}
for the transition matrix.

\begin{theorem}[{\cite[Theorem 5.8, Proposition 5.9]{RS-bitableaux}}]\label{thm:RS-triangular}
The matrix in \eqref{eq:transition} is upper unitriangular for iterated dominance:
\begin{equation}\label{eq:rs-triangular}
 d_{v,w}=0\quad\text{unless }v\preccurlyeq_I w,
 \qquad d_{w,w}=1.
\end{equation}
All its entries are non-negative integers.
\end{theorem}

\begin{proof}
The vanishing and diagonal assertions are
\cite[Theorem~5.8 and Proposition~5.9]{RS-bitableaux}, under the
convention comparison following \eqref{eq:order-pullback}. Positivity follows from
\cite[(3.4)]{RS-bitableaux}. For the restriction to maximal double-coset
representatives with repeated contents, see \cite[Corollary~5.11]{RS-bitableaux}.
\end{proof}

\section{Bernstein--Zelevinsky specialization}
We further specialize the setting of the previous section to work with (enhanced) multisegments.

Let
\[
 \wh A=\ZZ[x_{a,b}]_{a\leq b\in \ZZ}
\]
and define the quotient \(\psi:A\to\wh A\) by
\begin{equation}\label{eq:specialization}
 \psi(x_{a,b})=
 \begin{cases}
   x_{a,b},&a\leq b,\\
   1,&a=b+1,\\
   0,&a>b+1.
 \end{cases}
\end{equation}
Write \(\wh A_{\lambda,\mu}=\psi(A_{\lambda,\mu})\), and decorate the
images under \(\psi\) by hats.

Let \(\wh\cM(\lambda,\mu)\subseteq\cM(\lambda,\mu)\) consist of the
double cosets whose matrix \eqref{eq:matrix} is supported on \(a\leq b+1\).  In
other words,
\begin{equation}\label{eq:support}
 w\in\wh\cM(\lambda,\mu)
 \quad\Longleftrightarrow\quad
 \lambda_i\leq\mu_{\widetilde w(i)}+1
 \quad(1\leq i\leq l).
\end{equation}
Let \(\cM_0(\lambda,\mu)\) be the subset for which the stronger
support condition \(a\leq b\) holds.

We write
\[
\cM_0 = \bigsqcup_{(\lambda,\mu)\in \cQ} \cM_0(\lambda,\mu) \;\subset\; \wh\cM = \bigsqcup_{(\lambda,\mu)\in \cQ} \wh\cM(\lambda,\mu)\; \subset \cM
\]
for the resulting sub-monoids.

\begin{theorem}\label{thm:three-specialized-bases}
For every \(\lambda,\mu\in \cP_l\), each of
\begin{equation}\label{eq:specialized-bases}
 \{\wh x(\lambda,\mu,w)\},\qquad
 \{\wh C(\lambda,\mu,w)\},\qquad
 \{\wh R(\lambda,\mu,w)\},
\end{equation}
indexed by \(w\in\wh\cM(\lambda,\mu)\), is a \(\ZZ\)-basis of
\(\wh A_{\lambda,\mu}\). Moreover $\wh C(v)=0$ for
$v\in\cM(\lambda,\mu)\setminus\wh\cM(\lambda,\mu)$, and for $w\in\cM(\lambda,\mu)$,
\begin{equation}\label{eq:specialized-triangular}
 \wh R(\lambda,\mu,w)
 =\sum_{v\in\wh\cM(\lambda,\mu)}d_{\widetilde v,\widetilde w}
   \wh C(\lambda,\mu,v).
\end{equation}
\end{theorem}

\begin{proof}
The matrices $(m_{a,b}(w))$ that are supported on \(a\leq b+1\) give distinct monomials after
\eqref{eq:specialization}. Their entries on \(a=b+1\) are forced by their row and column
sums once the entries on \(a\leq b\) are fixed.  Hence the first set of monomials
in \eqref{eq:specialized-bases} is a basis.

Note that \eqref{eq:kl-basis} is a unitriangular change of basis with respect to the Bruhat order. Furthermore, the condition in \eqref{eq:support} is a Bruhat order ideal: the sums $\sum_{a\geq t,\,b+1\leq t-1}m_{a,b}(w)$ vanish for all $t$, and they increase as $w$ increases in Bruhat order \cite[Proposition~2.3(3)]{Henderson}.  

Hence, an application of $\psi\circ \varphi_{\lambda,\mu}$ shows that the second set is a basis as well, and that $\wh C(w)=0$ for any \(w\in \cM(\lambda,\mu)\setminus \wh\cM(\lambda,\mu)\). The last fact, together with Proposition~\ref{prop:canonical}, provides \eqref{eq:specialized-triangular}.

The observation that the order in \eqref{eq:order-pullback} is a partial order on this fixed finite set, and an application of Theorem~\ref{thm:RS-triangular}, give that the matrix in \eqref{eq:specialized-triangular} is unitriangular.
\end{proof}

\subsection{Enhanced multisegments}
A \emph{segment} is an interval
\([c,d]=\{c,c+1,\ldots,d\}\) with integers \(c\leq d\).  Let
\(b([c,d])=c\) and \(e([c,d])=d\).  We also use the \emph{dummy} symbol
\[
 \delta_a=[a,a-1].
\]

An \emph{enhanced multisegment} is a finite formal sum of segments and dummy symbols.

The matrix \eqref{eq:matrix} identifies \(w\in\wh\cM(\lambda,\mu)\) with the
enhanced multisegment
\begin{equation}\label{eq:multisegment}
 \wh{\mathfrak m}(w)=\sum_{a\leq b+1}m_{a,b}(w)[a,b].
\end{equation}
The set of enhanced multisegments $\wh{\Mult}$ is thus identified with the monoid $\wh\cM$.

Conversely, an enhanced multisegment $\m$ has endpoint multisets
$\lambda_{\m},\mu_{\m}$. Its multiplicity matrix determines a unique
$w_{\m}\in\wh\cM(\lambda_{\m},\mu_{\m})$ with $\wh\m(w_{\m})=\m$.
Write $\RSK(\m)=\RSK_{\lambda_{\m},\mu_{\m}}(w_{\m})$.

An \emph{enhanced ladder} is an enhanced
multisegment which can be written as
\(\m=[a_1,b_1]+\cdots+[a_l,b_l]\) with
\(a_1<\cdots<a_l\) and \(b_1<\cdots<b_l\). In other words, $\lambda_{\m},\mu_{\m}$ are regular, and $w_{\m}= \id$.

An enhanced multisegment is \emph{genuine} if it
contains no dummy symbols. Genuine multisegments, a set we denote as $\Mult\subset \wh{\Mult}$, now correspond to the sub-monoid \(\Mult\cong\cM_0\subset \wh\cM\) under this identification.

We note that both $\cM_0, \wh\cM$ are closed under the involution $w\mapsto (w^{-1})^\vee$, which is then transported to $\Mult, \wh{\Mult}$. Concretely, for $\m = \sum_i [a_i,b_i]\in \wh{\Mult}$, we have $\m^\vee= \sum_i [-b_i,-a_i]$.

For any $w\in \wh\cM$, deleting the summands \([a,a-1]\) out of $\wh{\m}(w)$ gives a unique genuine
multisegment \(\mathfrak m(w)\in \Mult\).

We write \(x(\mathfrak m)=\wh x(\lambda_{\mathfrak m},\mu_{\mathfrak m},w_{\mathfrak m})\in \wh A\), for any $\mathfrak{m}\in \Mult$.

\subsection{Dummy cancellation}

For \(d\in\cP\), let \(d^-\in \cP\) be defined by
\(d^-(a)=d(a+1)\).  The identity double coset \(\id(d):=\id\in\wh\cM(d,d^-)\) defines the
dummy multisegment \(\wh{\mathfrak m}(\id(d))=\sum_a d(a)[a,a-1]\).  If
\[
 (\lambda',\mu')=(\lambda,\mu)+(d,d^-)\in \cQ,
\]
define
\begin{equation}\label{eq:adjoin-dummies}
 \iota_d:\wh\cM(\lambda,\mu)\longrightarrow
 \wh\cM(\lambda',\mu')\;,\quad \iota_d(w) = w + \id(d)\;.
\end{equation}
At the matrix level this means
\begin{equation}\label{eq:dummy-matrix}
 m_{a,b}(\iota_d(w))=m_{a,b}(w)+
 \begin{cases}d(a),&b=a-1,\\0,&b\neq a-1.
 \end{cases}
\end{equation}

Since $\psi(x(d,d^-,\id(d)))=1$, we have
$\wh x(\lambda',\mu',\iota_d(w))=\wh x(\lambda,\mu,w)=x(\m(w))$.

\begin{lemma}\label{lem:dummy-cancellation}
For \eqref{eq:adjoin-dummies},
\begin{equation}\label{eq:cancel}
 \wh C(\lambda',\mu',\iota_d(w))
 =\wh C(\lambda,\mu,w).
\end{equation}
Consequently, for a genuine multisegment $\m\in \Mult$, the common value \(C(\mathfrak m) =\wh C(\lambda,\mu,w) \) is well-defined for
every \(w\in\wh\cM\) with $\m= \m(w)$.
\end{lemma}

\begin{proof}
By \eqref{eq:kl-basis} we have $\wh{C}(u) = \sum_{v\in \cM(\alpha,\beta)}p_{u,v} \wh{x}(v)$, for any $u\in \cM(\alpha,\beta)$, with $p_{u,v}= \sum_{v_1\in v}\eps(\widetilde{u}v_1)
 P_{w_0v_1,w_0\widetilde{u}}(1)$ being sums of the inverse Kazhdan--Lusztig polynomials.

In our setting, Henderson's \cite[Theorem~3.3(4)]{Henderson} claims that $p_{w,v} = p_{\iota_d(w),\iota_d(v)}$. The statement on the $\wh{C}$ basis then follows out of the same property for the $\wh{x}$ basis.
\end{proof}

For $\widehat{\m}\in\wh{\Mult}$ write
$\wh R(\widehat{\m})=\wh R(\lambda_{\widehat{\m}},\mu_{\widehat{\m}},w_{\widehat{\m}})$
and similarly for $\wh C(\widehat{\m})$. For $\m\in\Mult$ put $R(\m)=\wh R(\m)$.

\begin{example}\label{ex:dummy}
Let us note that, as opposed to the situation in Lemma \ref{lem:dummy-cancellation} for the dual-canonical basis, $d\in \cP$ may exist so that for $(\lambda',\mu')=(\lambda_{\mathfrak m},\mu_{\mathfrak m})+(d,d^-)$, the elements $R(\mathfrak m), \wh R(\lambda',\mu',\iota_d(w_{\mathfrak m}))\in \wh{A}_{\lambda',\mu'}$ become distinct. For example, $R([1,2])=x_{1,2}$, while $\widehat{R}([1,2]+[2,1] )= x_{1,1}x_{2,2}$.
\end{example}

Define a relation on \(\Mult\) as follows.  For \(\mathfrak m,\mathfrak n\in
\Mult\), put
\begin{equation}\label{eq:global-order}
 \mathfrak m\preccurlyeq_{\!\RSK}\mathfrak n
\end{equation}
if a dummy multiset \(d\in \cP\) exists such that
\(\wh{\mathfrak m}=\mathfrak m+\sum_a d(a)\delta_a\in \wh{\Mult}\)  has $(\lambda_{\wh{\mathfrak m}},\mu_{\wh{\mathfrak m}})=(\lambda_{\mathfrak n},\mu_{\mathfrak n})$, and

\[
 w_{\wh{\mathfrak m}}\preccurlyeq_I w_{\mathfrak n}
\]
in their common double-coset set, ordered by \eqref{eq:order-pullback}.

We write $\m\prec_{\!\RSK}\mathfrak n$ if \eqref{eq:global-order} holds and $\m\ne\mathfrak n$.

\begin{theorem}\label{thm:global-triangularity}
The elements \(\{R(\mathfrak m):\mathfrak m\in\Mult\}\) form a
\(\ZZ\)-basis of \(\wh A\).  If
\begin{equation}\label{eq:global-expansion}
 R(\mathfrak n)=\sum_{\mathfrak m\in\Mult}
 a_{\mathfrak m,\mathfrak n}C(\mathfrak m),
\end{equation}
then
\begin{equation}\label{eq:global-unitriangular}
 a_{\mathfrak m,\mathfrak n}=0
 \quad\text{unless }\mathfrak m\preccurlyeq_{\!\RSK}\mathfrak n,
 \qquad
 a_{\mathfrak n,\mathfrak n}=1.
\end{equation}
\end{theorem}

\begin{proof}
Theorem~\ref{thm:RS-triangular} together with \eqref{eq:specialized-triangular}
and \eqref{eq:cancel} gives \eqref{eq:global-unitriangular} directly.

Theorem~\ref{thm:three-specialized-bases} and Lemma~\ref{lem:dummy-cancellation} show that $\{C(\m)\}_{\m\in\Mult}$ forms a $\ZZ$-basis.

Only finitely many multisegments are reachable by descending chains in
\eqref{eq:global-order} from a given one, since both endpoint multisets
can only shrink. Thus it suffices to prove acyclicity of the strict relation,
as a linear extension then makes \eqref{eq:global-expansion} unitriangular.


For a relation \(\mathfrak m\preccurlyeq_{\!\RSK}\mathfrak n\), we must have $\ell(\lambda_{\mathfrak m})\leq \ell(\lambda_{\mathfrak n})$.

Thus, in a directed cycle the value of $\ell(\lambda_{\mathfrak m})$ would be constant.  All vertices of the cycle would then have the
same endpoint contents, and the cycle would lie inside the partial order \eqref{eq:order-pullback}, a contradiction.  
\end{proof}

\begin{remark}
The relation \eqref{eq:global-order} is not a partial order, as transitivity can fail. Take
\[
 \begin{aligned}
 X&=[1,2]+[2,5]+[3,4],\\
 Y&=[1,4]+[2,2]+[3,5],\\
 Z&=[1,3]+[2,2]+[3,5]+[4,4].
 \end{aligned}
\]
We have $X\prec_{\!\RSK}Y$ since $132\preccurlyeq_I213$.
Adjoining $\delta_4$ to $X$ and $Y$ gives the permutations $1432$ and
$3142$, respectively, while $w_Z=2143$. Thus $Y\prec_{\!\RSK}Z$ since
$3142\preccurlyeq_I2143$, but $X\not\preccurlyeq_{\!\RSK}Z$ since
$(2,1,1)$ does not dominate $(2,2)$.
\end{remark}

\section{Catalan combinatorics}

\subsection{Noncrossing matchings and equal bipartitions}
For $l\geq1$, a \emph{noncrossing matching of length $l$} is a collection
$B$ of $l$ pairwise disjoint two-element subsets of $[2l]$ such that there are no indices $1\leq i<j<r<s\leq 2l$ with $\{i,r\},\{j,s\}\in B$.

We denote the set of such matchings by $\cNC_l$. Its cardinality is the Catalan number
$C_l=\frac1{l+1}\binom{2l}{l}$.

We write $[2l] = \{1,\ldots,l, \bar{l},\ldots,\bar{1}\}$, with $\bar{j} = 2l+1-j$, and arrange these labels clockwise on a circle. We draw the circle
flattened, with the upper and lower vertices on two lines.

\begin{example}\label{ex:matching}
For $l=5$ the matching of Example~\ref{ex:intro} is
\[
 B=\bigl\{\{1,4\},\{2,3\},\{5,\bar1\},
          \{\bar2,\bar3\},\{\bar4,\bar5\}\bigr\}
 \qquad \rsflat{}{-1}
\]
\end{example}

A noncrossing matching $B\in \cNC_l$ now amounts to a drawing of non-intersecting chords within the circle that pairs up all $2l$ points.

Consider also the set
\[
 \cE_l=\left\{A:[2l]\longrightarrow\{1,-1\}:
                   \sum_{i=1}^{2l}A(i)=0\right\},
\]
which we view as \emph{equal bipartitions} of size $l$, that is, ordered partitions of $[2l]$ into two sets of size $l$.

A bipartition $A\in \cE_l$ is \emph{compatible} with a matching $B\in \cNC_l$, written $B\models A$, when $A(i)=-A(j)$ holds, for all chords $\{i,j\}\in B$.

Define the sets
\[
\cNC_l[A] = \{B\in \cNC_l\,:\, B\models A\}\;,\quad \cE_l[B] = \{A\in \cE_l\,:\, B\models A\}\;.
\]
\begin{example}\label{ex:alternating}
The alternating bipartition $A_0(r)=(-1)^r$ satisfies
$\cNC_l[A_0]=\cNC_l$, since every chord encloses an even number of vertices.
\end{example}

For a fixed matching $B$ one has two choices for the signs of a bipartition $A\in\cE_l[B]$ on each chord and so $|\cE_l[B]|=2^l$ for every $B\in\cNC_l$. 

\subsubsection{Dihedral actions}
The cyclic group $C_{2l}=\ZZ/(2l\ZZ)$ acts on $[2l]$ by translation.
Let $\theta(i)=2l+1-i$ and set $\mathrm{Dih}_{4l}=C_{2l}\rtimes\langle\theta\rangle$,
where $\theta a\theta=-a$. This group acts on $\cNC_l$ and $\cE_l$ by
\[
 g.B=\{\{g.i,g.j\}:\{i,j\}\in B\},\qquad
 (g.A)(i)=A(g^{-1}.i).
\]
Rotations and reflections preserve compatibility.

\subsubsection{The canonical compatible matching}\label{sec:cyclic-cuts}

We now describe a pair of maps
\[
\iota: \cNC_l\to \cE_l\;,\qquad \pi:\cE_l\to \cNC_l\;,
\]
with $B\models A$ whenever $A=\iota(B)$ or $B=\pi(A)$. In Theorem \ref{thm:cyclic-socle} we will give the representation-theoretic significance of $\pi$ and in \ref{cor:rsk-squares} we note that $\iota$ is essentially an RSK map.

For a matching $B\in \cNC_l$, the bipartition $A=\iota(B)$ is defined by assigning $A(i)=1$ and $A(j)=-1$, for each chord $\{i<j\}\in B$.

For $a\in C_{2l}$, read the vertices clockwise starting immediately after
$a$, with $a=0$ meaning that we start at $1$. The section
$\iota_a(B)=a.(\iota((-a).B))$ assigns $+1$ to the first endpoint of
each chord encountered in this order and $-1$ to the second. Reflection
reverses the order, so $\theta.\iota(B)=-\iota(\theta.B)$ and
\begin{equation}\label{eq:dihedral}
 \theta.\iota_{-a}(B)=-\iota_a(\theta.B).
\end{equation}

To define $\pi$, read $+1$ as an opening parenthesis and $-1$ as a closing
parenthesis. Put $H_A(0)=0$ and $H_A(r)=\sum_{i=1}^r A(i)$ for $1\le r\le 2l$.
The image of $\iota$ consists precisely of the words with $H_A(r)\ge0$ for
all $r$. Its inverse $\pi_0$ pairs each closing parenthesis with the most
recent opening parenthesis still unpaired. 

For any $A\in\cE_l$, choose $0\leq a<2l$ minimizing $H_A(a)$ and cut
the boundary in the gap immediately after $a$ (before $1$ if $a=0$).
Read clockwise from this cut. All partial sums in this order are nonnegative, so the same
rule pairs all the vertices. Thus
\[
 \pi(A)=a.\pi_0((-a).A).
\]
Whenever the reading reaches another minimum of $H_A$, every
parenthesis read so far has found its partner. Thus the intervals
between successive minima are matched independently, and we can
start at any minimum. Compare the cyclic parenthesization
in \cite[\S4.1]{Kim}.

Conversely, read the chords of $B$ from any cut. Since the chords
do not cross, each second endpoint closes the most recent opening
still unpaired. Thus varying the cut recovers precisely the words
in $\pi^{-1}(B)$. In the first shaded diagram of the introduction,
$H_A$ has its unique minimum at $8=\bar3$, giving $A=\iota_8(B)$.
The middle diagram shows the same matching with a different word.
Its three minimizing gaps give $\iota_5(B)=\iota_7(B)=\iota_9(B)$.

\begin{proposition}\label{prop:cyclic-fibres}
\begin{enumerate}
\item
The map $\pi$ is well defined and $C_{2l}$-equivariant.
\item The composition $\pi\circ \iota$ is the identity map on $\cNC_l$. In particular, $\iota$ is injective, and $\pi$ is surjective.
\item Inclusions $\pi(A)\in \cNC_l[A]$ and $\iota(B)\in \cE_l[B]$ hold, for any bipartition $A\in \cE_l$ and any matching $B\in \cNC_l$. Moreover, $\pi^{-1}(B)\subset \cE_l[B]$.

\item For all $a\in C_{2l}$, $\pi\circ\iota_a$ is the identity on $\cNC_l$.
Moreover,
\[
 \pi^{-1}(B)=\{\iota_a(B):a\in C_{2l}\}.
\]

\end{enumerate}
\end{proposition}

The fiber in Proposition~\ref{prop:cyclic-fibres}(4) has a geometric
description. Choose a region $U$ of the disk cut along the chords of $B\in \cNC_l$. Orient each
chord with $U$ on its right and mark the initial endpoint of that orientation as $+1$ and its
final endpoint as $-1$. This gives $A=\iota_a(B)$ for any boundary gap $a$
incident with $U$. These are exactly the gaps
where $H_A$ is minimal. Thus the $l+1$ regions defined by the cutting of the disk along the chords of $B$ index the distinct bipartitions in $\pi^{-1}(B)$. The region at the gap before vertex~$1$ gives $\iota(B)$.

\Needspace{13\baselineskip}
\begin{example}\label{ex:regions}
For $B$ as in Example~\ref{ex:matching}, passing between the two shaded regions reverses the orientation on $\{\bar2,\bar3\}$ alone. The strokes mark
the boundary gaps incident with each region.
\begingroup
\def\regionpic#1{%
  \begin{tikzpicture}[x=.66cm,y=.70cm,baseline=(current bounding box.center),line cap=round]
    \ifnum#1=5
      \fill[rsblue!15] (5,1)--(5.3,1)..controls (6.1,1) and (6.1,-1)..(5.3,-1)
        --(5,-1)..controls +(0,.52) and +(0,.52)..(4,-1)
        --(3,-1)..controls +(0,.52) and +(0,.52)..(2,-1)
        --(1,-1)..controls +(0,1.05) and +(0,-1.05)..cycle;
    \else
      \fill[rsblue!18] (2,-1)..controls +(0,.52) and +(0,.52)..(3,-1)--cycle;
    \fi
    \rsrim{5}\rsfivechords
    \ifnum#1=5
      \rsboundarymarks{5}{1,2}{2,4}{rsblue}
      \draw[rsblue,-{Stealth[length=3.3pt,width=3.2pt]}] (2.66,-.619)--(2.43,-.612);
      \draw[rsred,line width=1.1pt] (5.74,0)--(6.06,0)
        (1.5,-.85)--(1.5,-1.15) (3.5,-.85)--(3.5,-1.15);
    \else
      \rsboundarymarks{5}{1,2}{3,4}{rsblue}
      \draw[rsblue,-{Stealth[length=3.3pt,width=3.2pt]}] (2.34,-.619)--(2.57,-.612);
      \draw[rsred,line width=1.1pt] (2.5,-.85)--(2.5,-1.15);
    \fi
  \end{tikzpicture}}
\[
 \begin{array}{c@{\qquad\qquad}c}
   \regionpic{5} & \regionpic{8}\\[2pt]
   \iota_5(B)=\iota_7(B)=\iota_9(B) & \iota_8(B)
 \end{array}
\]
\endgroup
\end{example}

\subsection{Bitableaux and partial matchings}

\subsubsection{Two-part regular decompositions}\label{sec:two-parts}

For multisets $\lambda,\mu\in \cP_l$ we define a natural embedding $\alpha: \cL_2(\lambda,\mu)\hookrightarrow \cE_l$ as follows. For a regular decomposition $(\boldsymbol{\rho},\boldsymbol{\nu})\in \cL_2(\lambda,\mu)$, take the corresponding coloring functions
\[
c_1 =c_{\std(\boldsymbol{\rho})}, c_2= c_{\std(\boldsymbol{\nu})}:\{1,\ldots,l\}\to \{1,2\}\;,
\]
and define $\alpha(\boldsymbol{\rho},\boldsymbol{\nu}):[2l]\to \{1,-1\}$ by
\[
 \alpha(\boldsymbol{\rho},\boldsymbol{\nu})(i) = \left\{\begin{array}{cc}
    1  & c_1(i)=1 \\
     -1 &  c_1(i)=2
\end{array}\right.,\; \alpha(\boldsymbol{\rho},\boldsymbol{\nu})\left(\bar{j}\right) = \left\{\begin{array}{cc}
    1  & c_2(j)=2 \\
     -1 &  c_2(j)=1
\end{array}\right.,\; \forall 1\leq i,j\leq l\;.
\]
Clearly $\alpha$ is a well-defined injective map, for which $\alpha(\boldsymbol{\rho},\boldsymbol{\nu})$ depends only on the standardization $(\std(\boldsymbol{\rho}),\std(\boldsymbol{\nu}))\in \cL_2(\stcontent l,\stcontent l)$.

Moreover, the map $\cL_2(\stcontent l,\stcontent l)\overset{\alpha}{\rightarrow}\cE_l$ is a bijection, as evident from its inverse $\alpha^{-1}(A) = ((\rho^1,\rho^2),(\nu^1,\nu^2))$ that is given by the sets
\[
 \rho^r=\{1\leq i\leq l:A(i)=(-1)^{r-1}\},\qquad
 \nu^r=\{j\in[l]:A(\bar j)=(-1)^r\}.
\]

Recalling the dihedral action on $\cE_l$, we see that the property
\begin{equation}\label{eq:transpose-sign}
 \alpha(T^t)=-\theta.\alpha(T)
\end{equation}
holds with respect to transposition of bitableaux.

Write $\cS_k(\lambda)=\cS(\lambda)\cap\cL_k(\lambda)$ and let
\[
\cS_{\leq2}(\lambda) = \bigsqcup_{k=0}^2\cS_k(\lambda)
\]
be the set of semistandard tableaux with at most two rows. It is nonempty
precisely when $\lambda(a)\le2$ for all $a$. We use the same subscript for
bitableaux whose common shape has at most two rows.

The embedding $\kappa:\cS_{\leq2}(\lambda)\hookrightarrow\cL_2(\lambda)$
pads the tableau with empty rows at the end. In particular,
$\kappa(\lambda)=(\lambda,0)$ for a one-row tableau. Applying this to
both components gives
\[
\kappa: \cS_{\leq2}(\lambda,\mu)\hookrightarrow \cL_{2}(\lambda,\mu)\;,
\]
and we define analogous maps on inverted tableaux
\[
\kappa: \cS_{\leq2}^\vee(\lambda)\hookrightarrow \cL_{2}(\lambda)\;,\quad \kappa: \cS_{\leq2}^\vee(\lambda,\mu)\hookrightarrow \cL_{2}(\lambda,\mu)\;.
\]
For inverted one-row tableaux the empty row is placed first:
$\kappa(\lambda)=(0,\lambda)$. The empty tableau is padded to $(0,0)$
in either convention.

\subsubsection{Partial matchings}
For $l\geq1$, a \emph{partial noncrossing matching of length $l$} is a
collection $D$ of pairwise disjoint two-element subsets of $[l]$ subject to two conditions.
\begin{enumerate}
 \item Its chords do not cross: there are no
 \(\{i,r\},\{j,s\}\in D\) with
 \(i<j<r<s\).
 \item No unmatched vertex lies below a chord: if \(\{i,j\}\in D\)
 with \(i<r<j\), then \(r\) belongs to a chord of \(D\).
\end{enumerate}

We denote by $\cD_l$ the set of partial noncrossing matchings of length $l$.

For a chord \(\{i,j\}\in D \in \cD_l\) with \(i<j\), call \(i\) its left endpoint
and \(j\) its right endpoint.  Let \(D^+\), \(D^-\), and \(D^0\)
be the sets of left endpoints, right endpoints, and unmatched
vertices, respectively. Thus, each $D\in \cD_l$ provides an $l$-partition $\boldsymbol{\nu}(D) = (D^+,D^0,D^-)$. 

We also write the $l$-partitions $\boldsymbol{\nu}(D)^+ = (D^+\sqcup D^0,D^-)$, and $\boldsymbol{\nu}(D)^- = (D^+, D^0\sqcup D^-)$.

For a multiset \(\lambda\in\cP_l\), say that \(D\in \cD_l\) is \(\lambda\)-admissible if $\boldsymbol{\nu}(D)$ (equivalently, $\boldsymbol{\nu}(D)^+$ or $\boldsymbol{\nu}(D)^-$) is $\lambda$-admissible. In other words, $D$ is $\lambda$-admissible, if \(\{i,i+1\}\in D\) whenever \(\lambda_i=\lambda_{i+1}\).
Denote the set of these matchings by $\cD(\lambda)\subset \cD_l$.

\begin{lemma}\label{lem:arc-tableau}
For a multiset $\lambda\in\cP_l$ and a tableau
$\boldsymbol\rho\in\cS_{\leq2}(\lambda)$, there is a unique partial
matching $D=\beta(\boldsymbol\rho)\in\cD(\lambda)$ with
$\boldsymbol\nu(D)^+=\std(\kappa(\boldsymbol\rho))$. In other words,
the right endpoints of $D$ form the second row of the standardized tableau.
The resulting map is a bijection
$\beta:\cS_{\leq2}(\lambda)\xrightarrow{\sim}\cD(\lambda)$.
\end{lemma}
\begin{proof}
For $F=\{j_1<\cdots<j_t\}\subseteq[l]$, define
$F^\dagger=\{i_1,\ldots,i_{u_F}\}$ recursively by
\begin{equation}\label{eq:matching-recursion}
 A_r(F)=\{1,\ldots,j_r-1\}\setminus\bigcup_{s<r}\{i_s,j_s\},
 \qquad i_r=\max A_r(F),
\end{equation}
stopping when $A_r(F)$ is empty. Thus $u_F\leq t$.
If $u_F=t$, the pairs $\{i_r,j_r\}$ form a partial matching:
maximality of $i_r$ excludes both crossings and unmatched vertices
under a chord. Conversely, these two conditions force this choice
of $i_r$. In particular, $D^-$ determines $D$ uniquely.

Write $\std(\kappa(\boldsymbol\rho))=(R_1,R_2)$, with
$R_1=\{a_1<\cdots<a_{l-t}\}$ and $R_2=\{b_1<\cdots<b_t\}$.
The tableau condition gives
$a_1,\ldots,a_r,b_1,\ldots,b_{r-1}<b_r$, so
\[
 |A_r(R_2)|\geq(b_r-1)-2(r-1)\geq1.
\]
Hence $u_{R_2}=t$. Equal labels have consecutive standardized indices
in the first and second rows, so the recursion pairs them. This proves
that $\beta(\boldsymbol\rho)\in\cD(\lambda)$.

For surjectivity, take $D\in\cD(\lambda)$ and write
$D^-=\{j_1<\cdots<j_t\}$ and
$D^+\sqcup D^0=\{i'_1<\cdots<i'_{l-t}\}$. The partners of
$j_1,\ldots,j_r$ are distinct and less than $j_r$, whence
\[
 \#\bigl((D^+\sqcup D^0)\cap[1,j_r-1]\bigr)\geq r.
\]
Thus $i'_r<j_r$, and $\boldsymbol\nu(D)^+\in \kappa(\cS_{\leq2}([l]))$.
By $\lambda$-admissibility, replacing each index $i$ by $\lambda_i$
gives the required tableau $\boldsymbol\rho$.
\end{proof}

\Needspace{16\baselineskip}
\begin{example}\label{ex:partial}
Consider the tableaux $Q(u),Q(v)\in \cS_{\leq2}(\lambda)$ of Example~\ref{ex:dominance}, with $\lambda=(1,2,2,3,4)$. The two copies of $2$ become $2,3$
under standardization, and force the chord $\{2,3\}$ to appear in both $\beta(Q(u)), \beta(Q(v))\in \cD(\lambda)$. 
\newcommand{\rspartial}[1]{%
 \begin{tikzpicture}[x=.65cm,y=.64cm,baseline=(current bounding box.center),line cap=round]
  \draw[black!35] (.65,0)--(5.35,0);
  \draw[rsred,line width=.95pt] (2,0)..controls +(0,.72) and +(0,.72)..(3,0);
  \ifnum#1=1
    \draw[rsblue,semithick] (4,0)..controls +(0,.72) and +(0,.72)..(5,0);
    \def\freevertex{1}
  \else
    \draw[rsblue,semithick] (1,0)..controls +(0,1.42) and +(0,1.42)..(4,0);
    \def\freevertex{5}
  \fi
  \foreach \i in {1,...,5}{
    \node[below=2pt,font=\scriptsize] at (\i,0) {$\i$};
    \ifnum\i=\freevertex\relax
      \filldraw[draw=rsblue,fill=white,line width=.75pt] (\i,0) circle (2.05pt);
    \else
      \fill[rsblue] (\i,0) circle (2pt);
    \fi}
  \foreach \i in {2,3}{\fill[rsred] (\i,0) circle (2pt);}
  \path (.65,1.12) (5.35,1.12);
 \end{tikzpicture}}
\[
 \begin{array}{r@{\;}c@{\quad}c@{\quad}c@{\quad}c@{\quad}c}
 Q(u)={}&\rstab[1/0,0/1]{1,2,3}{2,4}{0}&\xrightarrow{\ \std\ }&
 \rstab[1/0,0/1]{1,2,4}{3,5}{0}&\longmapsto&\rspartial{1}\\[7pt]
 Q(v)={}&\rstab[1/0,0/1]{1,2,4}{2,3}{0}&\xrightarrow{\ \std\ }&
 \rstab[1/0,0/1]{1,2,5}{3,4}{0}&\longmapsto&\rspartial{2}
 \end{array}
\]
Read the second row of each standardized tableau from left to
right. After $3$ the first tableau gives $5$, whose partner is $4$.
The second gives $4$. Since $2$ and $3$ are already paired,
\eqref{eq:matching-recursion} joins $4$ to $1$, enclosing the first
chord. Thus $D=\beta(Q(v))$ has
\[
 D^-=\{3,4\},\qquad D^+=(D^-)^\dagger=\{1,2\},\qquad D^0=\{5\}.
\]
In $\boldsymbol\nu(D)=(D^+,D^0,D^-)$, we have
\[
 \boldsymbol\nu(D)^+=(\{1,2,5\},\{3,4\}),\qquad
 \boldsymbol\nu(D)^-=(\{1,2\},\{3,4,5\}).
\]
\end{example}

\subsubsection{Adjoining hemispheres}

The reflection $D\mapsto D^\vee$ is defined on $\cD_l$ by setting $D^\vee = \{\{l+1-i,l+1-j\}:\{i,j\}\in D\}$. For $D\in\cD(\lambda)$ we have $D^\vee\in \cD(\lambda^\vee)$.

This allows for a definition of another bijection
\[
\beta^\vee:\cS_{\leq2}^\vee(\lambda)\xrightarrow{\sim}
\cD(\lambda)\;,\quad \beta^\vee(\boldsymbol{\rho}) := \beta(\boldsymbol{\rho}^\vee)^\vee\;,
\]
for inverted tableaux with at most two rows.

For a pair of partial matchings $D,E\in \cD_l$ with $|D|=|E|=k$, we construct a noncrossing matching
\[
D\,\uplus\,E:= D\,\cup\,\bigl\{\{\bar i,\bar j\}:\{i,j\}\in E\bigr\}
 \,\cup\,\bigl\{\{u_s,\bar v_s\}:1\leq s\leq l-2k\bigr\}\in\cNC_l,
\]
where \(D^0=\{u_1<\cdots<u_{l-2k}\}\) and
\(E^0=\{v_1<\cdots<v_{l-2k}\}\) are the sets of unmatched vertices.
In particular $\theta.(D\uplus E)=E\uplus D$. We write
$(D\uplus E)^\vee=D^\vee\uplus E^\vee$ for reflection about the vertical axis.

\begin{example}\label{ex:join}
Let $D=\{\{2,3\}\}$ and $E=\{\{1,2\}\}$ in $\cD_4$.
The unmatched vertices (open circles on the left) are $D^0=\{1,4\}$
and $E^0=\{3,4\}$. Joining them in order adds
$\{1,\bar3\}$ and $\{4,\bar4\}$.
\begingroup
\def\joinexample#1{%
\begin{tikzpicture}[x=.55cm,y=.5cm,baseline=(current bounding box.center),line cap=round]
 \ifnum#1=0
  \draw[black!25] (.75,1)--(4.25,1) (.75,-1)--(4.25,-1);
  \node[left] at (.55,1) {$D$}; \node[left] at (.55,-1) {$E$};
 \else
  \draw[black!25] (.7,1)--(4.3,1)..controls (5,1) and (5,-1)..(4.3,-1)
    --(.7,-1)..controls (0,-1) and (0,1)..(.7,1);
  \draw[rsblue,semithick] (1,1)..controls +(0,-.95) and +(0,.95)..(3,-1)
    (4,1)--(4,-1);
 \fi
 \draw[rsblue,semithick] (2,1)..controls +(0,-.55) and +(0,-.55)..(3,1)
    (1,-1)..controls +(0,.55) and +(0,.55)..(2,-1);
 \foreach \i in {1,...,4}{
  \filldraw[draw=rsblue,fill=white] (\i,1) circle (1.8pt) (\i,-1) circle (1.8pt);
  \node[above=2pt,font=\scriptsize] at (\i,1) {$\i$};
  \ifnum#1=0 \node[below=2pt,font=\scriptsize] at (\i,-1) {$\i$};
  \else \node[below=2pt,font=\scriptsize] at (\i,-1) {$\bar\i$}; \fi}
 \ifnum#1=0
  \foreach \i in {2,3}{\fill[rsblue] (\i,1) circle (1.8pt);}
  \foreach \i in {1,2}{\fill[rsblue] (\i,-1) circle (1.8pt);}
 \else
  \foreach \i in {1,...,4}{\fill[rsblue] (\i,1) circle (1.8pt) (\i,-1) circle (1.8pt);}
 \fi
\end{tikzpicture}}
\[
 \joinexample{0}\qquad\longmapsto\qquad \joinexample{1}\;=D\uplus E .
\]
\endgroup
\end{example}

Conversely, any matching $B\in \cNC_l$ is uniquely presented as $B= B_N\,\uplus\,B_S$, for partial matchings $B_N,B_S\in\cD_l$ of equal size, by bisecting the circle diagram of $B$ into two hemispheres and erasing the chords that pass in between the hemispheres.

For multisets $\lambda,\mu\in \cP_l$, we write
\[
\cD(\lambda,\mu) = \{B\in \cNC_l\::\:  B_N\in \cD(\lambda),\, B_S\in \cD(\mu)\}\;,
\]
and the doubled map
\[
\beta: \cS_{\leq2}(\lambda,\mu)\xrightarrow{\sim} \cD(\lambda,\mu)\;,\quad (\boldsymbol{\rho},\boldsymbol{\nu})\mapsto \beta(\boldsymbol{\rho})\,\uplus\,\beta(\boldsymbol{\nu})
\]
becomes a bijection by Lemma \ref{lem:arc-tableau}. Similarly,
\[
\beta^\vee: \cS_{\leq2}^\vee(\lambda,\mu)\xrightarrow{\sim} \cD(\lambda,\mu)\;,\quad (\boldsymbol{\rho},\boldsymbol{\nu})\mapsto \beta^\vee(\boldsymbol{\rho})\,\uplus\,\beta^\vee(\boldsymbol{\nu})
\]

\begin{proposition}\label{prop:commute}
The following two squares commute.
\[
 \rssquare{\cS_{\leq2}(\lambda,\mu)}{\kappa}{\beta}{\iota}
 \qquad
 \rssquare{\cS^\vee_{\leq2}(\lambda,\mu)}{\kappa}{\beta^\vee}{\iota_l}
\]
\end{proposition}
\begin{proof}
For $B=D\uplus E$, the positive northern endpoints of $\iota(B)$
are $D^+\sqcup D^0$, and the negative southern endpoints are
$\overline{E^+\sqcup E^0}$. These encode the first rows under $\alpha$.
For $\iota_l(B)$ the corresponding sets are $D^+$ and $\overline{E^+}$,
which encode the inverted first rows.
\end{proof}

\begin{example}\label{ex:bitableaux}
For $\lambda=\mu=\stcontent5$, the matching $B$ of Example~\ref{ex:matching}
corresponds to the following ordinary and inverted bitableaux:
\[
\begin{array}{c@{\qquad}c}
 T^+=\left(\rsrows{1\;2\;5}{3\;4},\rsrows{1\;2\;4}{3\;5}\right)
 &T^-=\left(\rsrows{1\;2}{3\;4\;5},\rsrows{2\;4}{1\;3\;5}\right)\\[5pt]
 \alpha\kappa(T^+)=\iota(B)&\alpha\kappa(T^-)=\iota_5(B)\\[3pt]
 \rsflat{1,2,5,6,8}{0}&\rsflat{1,2,6,8,10}{5}
\end{array}
\]
Filled vertices are positive; the red stroke marks the cut. Moving
the cut from $0$ to $5$ reverses only the through chord $\{5,\bar1\}$.
\end{example}

\subsection{Temperley--Lieb projection}\label{sec:tl}

Place $l$ marked points on each of two horizontal lines. Draw a
permutation $w$ by moving the strand from the upper point $i$ to the
lower point $\overline{w(i)}$ through successive crossings of adjacent
strands. Use a reduced expression for $w$, so that any two strands
cross at most once. Smooth each crossing by joining the two upper ends
and the two lower ends as shown.
\[
\begin{tikzpicture}[baseline=-3pt,x=.8cm,y=.5cm,line width=.7pt,line cap=round]
 \draw[rsblue] (0,1)--(1,0) (1,1)--(0,0);
 \draw[-{Stealth[length=4pt]}] (1.35,.5)--(2.05,.5);
 \draw[rsblue] (2.4,1)..controls +(0,-.62) and +(0,-.62)..(3.4,1)
              (2.4,0)..controls +(0,.62) and +(0,.62)..(3.4,0);
\end{tikzpicture}
\]
Straightening the arcs, with the boundary fixed, and discarding closed
components produces a matching in $\cNC_l$.

Let $S_l^{\leq2}$ consist of the $321$-avoiding permutations, that is,
those having no $i<j<k$ with $w(i)>w(j)>w(k)$. Any two reduced expressions
for such a permutation are related by interchanging commuting adjacent
generators. These interchanges leave the smoothing unchanged. The diagram
basis of the Temperley--Lieb algebra therefore gives the bijection
\cite[\S3]{RS-TL}
\[
 \TL:S_l^{\leq2}\xrightarrow{\sim}\cNC_l.
\]

\Needspace{14\baselineskip}
\begin{example}\label{ex:smoothing}
The following is a visualization of $\TL(246135)$. 
\newcommand{\rswiredsix}[1]{%
 \begin{tikzpicture}[x=.58cm,y=.66cm,baseline=(current bounding box.center),
                     line cap=round,rsblue,semithick]
   \draw (1,3)--(1,1) (6,3)--(6,1)
         (2,3)--(2,2) (5,3)--(5,2);
   \foreach \i/\h in {3/3,2/2,4/2,1/1,3/1,5/1}{
     \ifnum#1=0
       \draw (\i,\h)--++(1,-1) ({\i+1},\h)--++(-1,-1);
     \else
       \draw (\i,\h)..controls +(0,-.55) and +(0,-.55)..({\i+1},\h);
       \draw (\i,{\h-1})..controls +(0,.55) and +(0,.55)..({\i+1},{\h-1});
     \fi}
   \foreach \i in {1,...,6}{
     \fill[black] (\i,3) circle (1.55pt) node[above=2pt,font=\scriptsize] {$\i$};
     \fill[black] (\i,0) circle (1.55pt) node[below=2pt,font=\scriptsize] {$\bar\i$};}
 \end{tikzpicture}}
\[
 \rswiredsix{0}\ \xrightarrow{\ \text{smooth}\ }\ \rswiredsix{1}\
 \xrightarrow{\ \text{straighten}\ }\
 \begin{tikzpicture}[x=.58cm,y=.87cm,baseline=(current bounding box.center),
                     line cap=round]
   \rsrim{6}
   \rsupperarc{1}{6}{1.65}\rsupperarc{2}{5}{1.10}\rsupperarc{3}{4}{.52}
   \rslowerarc{1}{2}{.56}\rslowerarc{3}{4}{.56}\rslowerarc{5}{6}{.56}
   \foreach \i in {1,...,6}{
     \fill (\i,1) circle (1.55pt) node[above=2pt,font=\scriptsize] {$\i$};
     \fill (\i,-1) circle (1.55pt) node[below=2pt,font=\scriptsize] {$\bar\i$};}
 \end{tikzpicture}
\]
\end{example}

For multisets $\lambda,\mu\in \cP_l$, we write the subset $\cM_{\leq2}(\lambda,\mu) = \RSK_{\lambda,\mu}^{-1}(\cS_{\leq2}(\lambda,\mu)) \subset \cM(\lambda,\mu)$ of double cosets. By Schensted's theorem and \eqref{eq:standardize-rsk},
\[
\cM_{\leq2}(\lambda,\mu) = \{w\in\cM(\lambda,\mu)\::\: \widetilde{w}\in S^{\leq2}_l\}.
\]
For a double coset $w\in \cM_{\leq2}(\lambda,\mu)$ we write $\TL_{\lambda,\mu}(w) = \TL(\widetilde{w})\in \cNC_l$.

\begin{proposition}\label{prop:TL-bij}
For all $\lambda,\mu\in \cP_l$, an equality of maps $\TL_{\lambda,\mu} = \beta\circ \RSK_{\lambda,\mu} = \beta^\vee\circ \RSK_{\lambda,\mu}^\vee$ holds.

In particular, $\TL_{\lambda,\mu}:\cM_{\leq2}(\lambda,\mu)\xrightarrow{\sim} \cD(\lambda,\mu)$ is a bijection.

\end{proposition}
\begin{proof}
It suffices to assume that $\lambda=\mu = [l]$ and $\cM_{\leq2}(\lambda,\mu) = S^{\leq2}_l$.

The identity $\TL(w)=\beta(\RSK(w))$ for $w\in S^{\leq2}_l$ follows from
Benkart--Cho--Moon \cite[Theorem~5.6, Corollary~5.14, Lemma~5.16 and Remark~5.17]{BCM}.
Indeed, a left-moving trip starting at the top returns to the top precisely
when its starting vertex belongs to the second recording row. These vertices
are the right endpoints of the northern chords. Applying the same observation
to $w^{-1}$ gives the southern chords by Lemma~\ref{lem:arc-tableau}.

It is visible from the definition of the Temperley--Lieb projection that we have $\TL(w^\vee)= \TL(w)^\vee$ and the second equality thus follows.

\end{proof}

The Temperley--Lieb projection allows us to pull back the compatibility relation in the following manner. We say that a double coset $w\in \cM_{\leq2}(\lambda,\mu)$ and a regular decomposition $T\in \cL_2(\lambda,\mu)$ are compatible, and write $w \models T$, when $\TL_{\lambda,\mu}(w)\models \alpha(T)$.

We also write
\[
\cM_{\leq2}(\lambda,\mu)[T] = \{w\in \cM_{\leq2}(\lambda,\mu)\::\: w\models T\} = \TL_{\lambda,\mu}^{-1}\left( \cNC_l[\alpha(T)]\cap \cD(\lambda,\mu) \right)\;.
\]

\subsubsection{RSK transform as noncrossing matchings}

In the following squares we pad the RSK bitableaux to two rows. Thus the upper arrows are
\[
 \kappa\circ\RSK_{\lambda,\mu},\quad \kappa\circ\RSK^\vee_{\lambda,\mu}:
 \cM_{\leq2}(\lambda,\mu)\longrightarrow\cL_2(\lambda,\mu).
\]
We suppress $\kappa$ on these arrows. Propositions~\ref{prop:commute}
and~\ref{prop:TL-bij} give the following consequence.

\begin{corollary}\label{cor:rsk-squares}
The following two squares commute.
\[
 \rssquare{\cM_{\leq2}(\lambda,\mu)}{\RSK_{\lambda,\mu}}{\TL_{\lambda,\mu}}{\iota}
 \qquad
 \rssquare{\cM_{\leq2}(\lambda,\mu)}{\RSK^\vee_{\lambda,\mu}}{\TL_{\lambda,\mu}}{\iota_l}
\]
If $\TL_{\lambda,\mu}(w)=D\uplus E$, then $(D^-,E^-)$ are the
second rows of $\std(\kappa(Q(w),P(w)))$, while $(D^+,E^+)$ are the first
rows of the standardized inverted bitableau.
\end{corollary}


\begin{example}[Continuation of Example~\ref{ex:bitableaux}]\label{ex:squares}

For $w=35124\in S_5^{\leq2} = \cM_{\leq2}([5],[5])$, 
\[
\begin{tikzcd}[column sep=2.5em,row sep=1.8em]
 T^+\arrow[d,"\alpha\kappa"'] &35124\arrow[l,"\RSK"']\arrow[r,"\RSK^\vee"]\arrow[d,"\TL"]
 &T^-\arrow[d,"\alpha\kappa"]\\
 |[inner sep=0pt]|{\rsflat{1,2,5,6,8}{0}}
 &B\arrow[l,"\iota"]\arrow[r,"\iota_5"']
 &|[inner sep=0pt]|{\rsflat{1,2,6,8,10}{5}}
\end{tikzcd}
\]
\end{example}

\section{Representation theory}

\subsection{The integral category}

Fix \(v\in\mathbb C^\times\) which is not a root of unity.  For
\(n\geq1\), let \(H_n=H_n(v)\) be the $GL_n$-type affine Hecke algebra
generated by \(T_1,\ldots,T_{n-1}\) and commuting invertible elements
\(y_1,\ldots,y_n\), with relations
\begin{equation}\label{eq:hecke}
 \begin{gathered}
 T_iT_{i+1}T_i=T_{i+1}T_iT_{i+1},\qquad
 T_iT_j=T_jT_i\quad(|i-j|>1),\\
 (T_i-v^2)(T_i+1)=0,\qquad
 T_i y_i T_i=v^2y_{i+1},\qquad
 T_i y_j=y_jT_i\quad(j\neq i,i+1).
 \end{gathered}
\end{equation}
Put \(H_0=\mathbb C\).  Let \(\cC_{\ZZ}(H_n)\) be the category of
finite-dimensional \(H_n\)-modules on which every generalized
\(y_i\)-eigenvalue belongs to \(v^{2\ZZ}\), and set
\[
 \cC_{\ZZ}=\bigoplus_{n\geq0}\cC_{\ZZ}(H_n).
\]
The standard embeddings \(H_{m,n}:=H_m\otimes H_n\hookrightarrow H_{m+n}\)
give the exact induction product
\begin{equation}\label{eq:induction}
 M\circ N
 =H_{m+n}\otimes_{H_{m,n}}(M\boxtimes N).
\end{equation}
Let \(K_0(\cC_{\ZZ})\) be the resulting Grothendieck ring.

For a segment \([a, b]\), let \(Z[a,b]\) be the one-dimensional
\(H_{b-a+1}\)-module on which
\begin{equation}\label{eq:segment-char}
 T_i\mapsto-1,
 \qquad y_i\mapsto v^{2(b-i+1)}.
\end{equation}
The Zelevinsky classification associates to every genuine multisegment
\(\mathfrak m\in\Mult\) a standard $H_{|\m|}$-module \(\zeta(\mathfrak m)\) and its unique simple submodule \(Z(\mathfrak m)\).
Here $|\m|=\sum_{[a,b]\in\m}(b-a+1)$, and $\zeta(\m)$ is the
product of its segment modules in decreasing lexicographic order.
For enhanced multisegments, $Z$ means $Z$ of the genuine part.
With this normalization $Z[a,b]$ is the simple socle of
$Z[a,a]\circ\cdots\circ Z[b,b]$.

\subsubsection{Passage to smooth representations of $p$-adic groups.}
Let $\rho$ be an irreducible supercuspidal representation of
$\mathrm{GL}_d(F)$, for a $p$-adic field $F$, and put $\nu=|\det|_F$. On the category with
cuspidal support in $\{\rho\nu^i:i\in\ZZ\}$, the Bernstein equivalences
for the groups $\mathrm{GL}_{dn}(F)$ are exact, commute with normalized
parabolic induction and send $\rho\nu^i$ to $y_1\mapsto q_\rho^i$
\cite{BK}, \cite[Corollary~3.8 and Proposition~3.9]{Gur-JLMS}, where
$q_\rho$ is the Hecke parameter of the cuspidal line. Take $v^2=q_\rho$.
The segment $Z([a,b]_\rho)$ is the simple socle of the increasing
singleton product and the simple quotient of its reverse
\cite[\S4.1]{GL-RSK}. By Frobenius reciprocity \eqref{eq:segment-char}
is a quotient of the corresponding decreasing product on the Hecke side,
hence is the image of $Z([a,b]_\rho)$. Taking socles of standard ordered products
then identifies all the labels $Z(\m)$. For any other $v$ as above the integral
categories are identified, with their induction products and eigenvalue
exponents, through the same type $A_\infty$ quiver Hecke category
\cite[Theorem~3.1 and Corollary~3.3]{Gur-JLMS}. We use these identifications
throughout.

\subsection{RSK triangularity}

For regular $\lambda,\mu\in\cP_l$ with $\lambda_i\leq\mu_i+1$ for all $i$,
write $\ml_{\lambda,\mu}=\sum_i[\lambda_i,\mu_i]$ for the corresponding
enhanced ladder.

For a multisegment \(\mathfrak m\in \Mult\), let us consider its RSK-transform
\[
\RSK(\mathfrak m) := \RSK_{\lambda_{\m},\mu_{\m}}(w_{\mathfrak{m}}) = ((\rho_1,\ldots,\rho_k),(\nu_1,\ldots,\nu_k))\in \cS(\lambda_{\m},\mu_{\m})\;.
\]

Each pair of rows gives an enhanced ladder $\ml_{\rho_i,\nu_i}$ with
$w_{\ml_{\rho_i,\nu_i}}=\id\in\wh\cM(\rho_i,\nu_i)$. This follows from
Theorem~\ref{thm:three-specialized-bases}, since
$\prod_{i=1}^k\wh C(\rho_i,\nu_i,\id)=R(\m)\neq0$.
For the inverted transform see \cite[\S2.2 and Proposition~2.4]{GL-RSK}.


Define its \emph{RSK-standard $H_{|\m|}$-module} by
\begin{equation}\label{eq:rsk-module}
 \Gamma(\mathfrak m)
 =Z\!\left(\mathfrak{l}_{\rho_1,\nu_1}\right)
  \circ\cdots\circ
  Z\!\left(\mathfrak{l}_{\rho_k,\nu_k}\right).
\end{equation}
We similarly define the \emph{inverted RSK-standard $H_{|\m|}$-module}
\[
 \Gamma^\vee(\mathfrak m)
 =Z\!\left(\mathfrak{l}_{\rho'_1,\nu'_1}\right)
  \circ\cdots\circ
  Z\!\left(\mathfrak{l}_{\rho'_k,\nu'_k}\right)
\]
using the rows of the inverted RSK-transform
\[
 \RSK^\vee(\mathfrak m)
 =\RSK^\vee_{\lambda_{\m},\mu_{\m}}(w_{\mathfrak m})
 =((\rho'_1,\ldots,\rho'_k),(\nu'_1,\ldots,\nu'_k)).
\]
\begin{theorem}[Gurevich--Lapid]\label{thm:embedding}
For any multisegment \(\mathfrak m\in \Mult\), the simple module $Z(\m)$ can be embedded as a submodule of both $\Gamma(\m)$ and $\Gamma^\vee(\m)$. In both cases it is the unique simple submodule.
\end{theorem}
\begin{proof}
For $\Gamma^\vee(\m)$ the embedding is \cite[Theorem~4.3(3)]{GL-RSK}.
The claim on the socle follows by dualizing the corresponding statement about simple heads of
\cite[Theorem~7.9]{Gur-JLMS}. After forgetting the grading, quiver Hecke
duality fixes simples and reverses the factors.

Pullback by $T_i\mapsto T_{n-i}$, $y_j\mapsto y_{n+1-j}^{-1}$ takes
$Z[a,b]$ to $Z[-b,-a]$ and reverses the induction product.
It takes $\zeta(\m^\vee)$ to $\zeta(\m)$ up to reordering unlinked factors,
and hence $Z(\m^\vee)$ to $Z(\m)$. By \eqref{eq:rsk-transpose} it takes
$\Gamma^\vee(\m^\vee)$ to $\Gamma(\m)$. This proves the other assertion.

\end{proof}

\begin{theorem}\label{thm:categorification}
There is a ring isomorphism
\begin{equation}\label{eq:theta}
 \Theta:\wh A\xrightarrow{\sim}K_0(\cC_{\ZZ}),
 \qquad x_{a,b}\longmapsto[Z[a,b]],
\end{equation}
under which
\begin{equation}\label{eq:three-classes}
 \Theta(x(\mathfrak m))=[\zeta(\mathfrak m)],
 \qquad
 \Theta(C(\mathfrak m))=[Z(\mathfrak m)],
 \qquad
 \Theta(R(\mathfrak m))=[\Gamma(\mathfrak m)]
\end{equation}
hold, for all $\m\in\Mult$.
\end{theorem}
\begin{proof}
The polynomial presentation follows from \cite[Corollary~7.5]{Zel}.
For the simple classes we use the canonical basis theorem of Ariki
\cite{Ariki}, also announced by Grojnowski \cite[footnote~6]{Geck},
in the form of \cite[Proposition~7 and Theorem~12]{LNT}.
The twist $T_i\mapsto -v^2T_{n-i}^{-1}$, $y_j\mapsto y_{n+1-j}$ takes
the segments of \cite[Example~3]{LNT} to \eqref{eq:segment-char}
and reverses the factors, which has no effect in $K_0$. For the specialization,
compare \eqref{eq:kl-inverse} with \cite[(1.1) and Theorem~3.3(3)]{Henderson}.
For a ladder, \eqref{eq:minor} specializes to its simple class
\cite[\S5.4, Corollary~13]{LM-det}. Multiplication over the RSK rows
gives the last identity in \eqref{eq:three-classes}.
\end{proof}

Combining Theorems~\ref{thm:global-triangularity} and
\ref{thm:categorification} gives the first application and settles Conjecture 6.3 and Conjecture 6.4 of \cite{GL-RSK}

\begin{corollary}\label{cor:GL-conjectures}
The classes \([\Gamma(\mathfrak m)]\),
\(\mathfrak m\in\Mult\), form a \(\ZZ\)-basis of
\(K_0(\cC_{\ZZ})\).  Moreover,
\begin{equation}\label{eq:class-triangular}
 [\Gamma(\mathfrak n)]
 =[Z(\mathfrak n)]
 +\sum_{\substack{\mathfrak m
       \prec_{\!\RSK}\mathfrak n}}
 a_{\mathfrak m,\mathfrak n}[Z(\mathfrak m)],
 \qquad a_{\mathfrak m,\mathfrak n}\in\ZZ_{\geq0}.
\end{equation}
\end{corollary}

\begin{remark}\label{rem:GL-conventions}
In the notation of \cite[(4.1)]{GL-RSK}, $\Lambda(\m)=\Gamma^\vee(\m)$.
To draw our inverted tableaux as in \cite[\S2.2.1]{GL-RSK}, reverse
the order of the rows and read each row from right to left.
The equivalence in the proof of Theorem~\ref{thm:embedding} therefore
transfers Corollary~\ref{cor:GL-conjectures} to $\Lambda$.
Taking products over distinct cuspidal lines \cite[\S4.1, Remark~4.1]{GL-RSK}
proves \cite[Conjecture~6.4]{GL-RSK}.

This also settles the triangularity conjecture \cite[Conjecture~6.3]{GL-RSK}
with the following clarification. The order in \cite[\S6.2]{GL-RSK}
compares tableaux of equal content. If $Z(\m)$ occurs in $\Lambda(\mathfrak n)$,
first restore any missing endpoints of $\m$ as in \eqref{eq:global-order}
(see Example~\ref{ex:product}). In both tableaux the shape on entries
$\geq r$ then dominates the corresponding shape for $\mathfrak n$,
strictly for some comparison if $\m\ne\mathfrak n$. Indeed, passing to
ordinary RSK for $\mathfrak n^\vee$ interchanges the tableaux and turns
the cutoff into $\leq-r$.
\end{remark}

\subsection{Products of pairs of ladders}

We first rephrase the two-minor formula of Rhoades and Skandera.

\begin{theorem}[Rhoades--Skandera]\label{thm:rs-minors}
For any $T\in \cL_2(\lambda,\mu)$, a decomposition
\[
R(T) = \sum_{w\in \cM_{\leq2}(\lambda,\mu)[T]} C(w)
\]
holds in $A_{\lambda,\mu}$.
\end{theorem}
\begin{proof}
For $\lambda=\mu= [l]$, this is \cite[Proposition~4.4]{RS-TL}, using
\cite[Proposition~5]{RS-KL} to identify the immanants with $C_w$.
Apply $\varphi_{\lambda,\mu}$ to the formula for $\std(T)$.
Lemma~\ref{lem:multiplicative} gives the left side, and
Proposition~\ref{prop:canonical} retains precisely the maximal
representatives on the right, each once.
\end{proof}
Recall that a regular decomposition $T= ((\lambda^1,\lambda^2),(\mu^1,\mu^2)) \in \cL_2(\lambda,\mu)$ specifies a product of minors
\[
R(T) = C(\lambda^1,\mu^1, \id)C(\lambda^2,\mu^2,\id)\in A_{\lambda,\mu}\;,
\]
so that $(\lambda,\mu) =(\lambda^1,\mu^1) + (\lambda^2,\mu^2)$ in $\cQ$.

Write 
\[
\wh\cL_2(\lambda,\mu)=\{T\in \cL_2(\lambda,\mu)\::\: \wh{R}(T)\neq0\}\;.
\]

In other words, $T\in\wh\cL_2(\lambda,\mu)$ if and only if both
$\wh\cM(\lambda^i,\mu^i)$, $i=1,2$, are nonempty. In this case
$\ml_i(T)=\ml_{\lambda^i,\mu^i}$ are well-defined enhanced ladders with
$w_{\ml_i(T)}=\id\in\wh\cM(\lambda^i,\mu^i)$.

Conversely, each pair of enhanced ladders $\ml_1,\ml_2\in \wh{\Mult}$ defines a regular decomposition $T = T(\ml_1,\ml_2)\in \wh{\cL}_2(\lambda_{\ml_1+\ml_2},\mu_{\ml_1+\ml_2})$ with $\ml_i(T) = \ml_i$, and $\wh{R}(T) = \wh C(\ml_1)\wh C(\ml_2)\in\wh{A}$.

Put $\wh\cM_{\leq2}(\lambda,\mu)[T]=\wh\cM(\lambda,\mu)\cap\cM_{\leq2}(\lambda,\mu)[T]$.

\begin{corollary}\label{cor:specialized-minors}
For $T=T(\ml_1,\ml_2)\in\wh\cL_2(\lambda,\mu)$,
\[
 \wh C(\ml_1)\wh C(\ml_2)=
 \sum_{w\in\wh\cM_{\leq2}(\lambda,\mu)[T]} C(\m(w))
 \quad\text{in }\wh A_{\lambda,\mu}.
\]
\end{corollary}
\begin{proof}
Apply $\psi$ to Theorem~\ref{thm:rs-minors}.
Terms outside $\wh\cM(\lambda,\mu)$ vanish by
Theorem~\ref{thm:three-specialized-bases}.
\end{proof}

\begin{corollary}\label{cor:ladder-rule}
Let $T\in\wh\cL_2(\lambda,\mu)$ correspond to ladders $\ml_1,\ml_2$.
Then
\[
 [Z(\ml_1)\circ Z(\ml_2)]
 =\sum_{w\in\wh\cM_{\leq2}(\lambda,\mu)[T]}[Z(\m(w))],
\]
in $K_0(\cC_\ZZ)$, with distinct summands. In particular, the product is multiplicity-free.
\end{corollary}
\begin{proof}
Apply $\Theta$ to Corollary~\ref{cor:specialized-minors}. It is easy to verify that with fixed $(\lambda,\mu)$, distinct $w\in \wh{\cM}(\lambda,\mu)$ give distinct $\m(w)$.
\end{proof}
Thus, to decompose any product of two ladders, take the matchings
$B\in\cD(\lambda,\mu)$ compatible with $\alpha(T)$, recover
$w=\TL_{\lambda,\mu}^{-1}(B)$ by inverse RSK, and retain those
satisfying $\lambda_i\leq\mu_{\widetilde w(i)}+1$ for all $i$. 

\begin{example}\label{ex:product}
Take $\ml_1=[4,5]$ and $\ml_2=[1,3]+[2,6]+[5,7]$. The beginnings
are $\lambda=(1,2,4,5)$ and the ends are $\mu=(3,5,6,7)$.
Here $\alpha(T)$ is positive at $3,\bar1,\bar3,\bar4$.
Of the $14$ matchings in $\cNC_4$, $4$ pair opposite signs on
every chord, that is, are in $\cNC_4[\alpha(T)]$. They are drawn beside the ladders. In the identity diagram at the far right, the dashed chord joins two positive vertices.
\begingroup
\def\productdiagram#1#2{%
  \begin{tikzpicture}[x=.42cm,y=.48cm,baseline=(current bounding box.center),line cap=round]
    \rsrim{4}#1
    \rsboundarymarks{4}{3}{2}{rsred}
    \node[below,font=\small] at (2.5,-1.87) {$#2$};
  \end{tikzpicture}}
\[
  \rsladderplot{7}{4}{4/5/3}{1/3/1,2/6/2,5/7/4}
  \quad
  \productdiagram{\rsthrough{1}{1}\rsupperarc{2}{3}{.60}\rslowerarc{2}{3}{.60}\rsthrough{4}{4}}{\TL(1324)}
  \quad
  \productdiagram{\rsthrough{1}{1}\rsthrough{2}{4}\rsupperarc{3}{4}{.60}\rslowerarc{2}{3}{.60}}{\TL(1342)}
  \quad
  \productdiagram{\rsthrough{1}{3}\rsupperarc{2}{3}{.60}\rslowerarc{1}{2}{.60}\rsthrough{4}{4}}{\TL(2314)}
  \quad
  \productdiagram{\rsthrough{1}{3}\rsthrough{2}{4}\rsupperarc{3}{4}{.60}\rslowerarc{1}{2}{.60}}{\TL(2341)}
  \qquad
  \productdiagram{\rsthrough{1}{1}\rsthrough{2}{2}\rsthrough{4}{4}
    \draw[rsblue,semithick,dashed] (3,1)--(3,-1);}{\TL(1234)}
\]
\endgroup
Of the $4$ compatible matchings, $2341$ pairs $\lambda_4=5$ with $\mu_1=3$ and fails
\eqref{eq:support}. Hence the constituents are $Z(\m(1324))$,
$Z(\m(1342))$ and $Z(\m(2314))$. For the last of these the pair
$(\lambda_3,\mu_1)=(4,3)$ contributes a dummy, so
\[
  \m(2314)=[1,5]+[2,6]+[5,7],\qquad
  \widehat\m(2314)=\m(2314)+\delta_4 .
\]
\end{example}

\subsection{The socle map}
The product of two ladder representations has an irreducible socle
\cite[Proposition~6.15]{LM-ind}, \cite[\S4.2]{GL-RSK}. Hence Corollary~\ref{cor:ladder-rule}
defines a map
\[
 \soc_{\lambda,\mu}:\wh\cL_2(\lambda,\mu)\longrightarrow
 \wh\cM_{\leq2}(\lambda,\mu),\qquad
 Z(\m(\soc_{\lambda,\mu}(T)))\simeq\soc(Z(\ml_1)\circ Z(\ml_2)).
\]
For regular $\lambda,\mu$ with $\lambda_l\leq\mu_1$, a description was given in
\cite[Theorem~6.11 and Proposition~6.12]{Gur-quantum} in the Langlands
convention, which reverses the two factors for the socle
\cite[\S4.2]{GL-RSK}. Fischer--Reibnegger \cite[Theorem~4.1]{F-R}
treat more general pairs. We recall their mixed RSK description of the
regular fibers in Section~\ref{sec:mixed}.

For the remainder of this subsection assume $l\ge1$ and the \emph{saturated} condition
\[
 \wh\cM(\lambda,\mu)=\cM(\lambda,\mu),
 \qquad\text{equivalently}\qquad \lambda_l\leq\mu_1+1.
\]
Then $\wh\cL_2=\cL_2$. If $\lambda_l\leq\mu_1$, all the corresponding
multisegments are genuine. Set
$\cE(\lambda,\mu)=\alpha(\cL_2(\lambda,\mu))$.

\begin{theorem}\label{thm:cyclic-socle}
For saturated $\lambda,\mu\in \cP_l$ the following square commutes.
\[
\begin{tikzcd}[column sep=3.5em,row sep=2.2em]
 \cM_{\leq2}(\lambda,\mu)\arrow[d,"\TL_{\lambda,\mu}"']
 &\cL_2(\lambda,\mu)\arrow[l,"\soc_{\lambda,\mu}"']\arrow[d,hook,"\alpha"]\\
 \cD(\lambda,\mu)&\cE(\lambda,\mu)\arrow[l,"\pi"']
\end{tikzcd}
\]
In concrete terms, for a pair of ladders encoded by $T$, form the
cyclic parenthesis matching $B=\pi(\alpha(T))$. Then
\[
 \soc(Z(\ml_1)\circ Z(\ml_2))
 \simeq Z\bigl(\m(\TL_{\lambda,\mu}^{-1}(B))\bigr).
\]
\end{theorem}
Theorem \ref{thm:cyclic-socle} is proved in Section~\ref{sec:mixed}.

See Example \ref{ex:intro} for an illustration of the commutativity relation in Theorem \ref{thm:cyclic-socle}.

\begin{example}\label{ex:reversal}
Consider the two ladders
\[
 \ml_1=[2,6]+[3,8]+[6,9],\qquad
 \ml_2=[1,7]+[4,8]+[5,10].
\]
Here $\lambda=[6]$ and $\mu=(6,7,8,8,9,10)$. Write
$A_{ij}=\alpha(T(\ml_i,\ml_j))$. In either order the first ladder
receives the left copy of the common end $8$. Thus the signs at
$\bar3,\bar4$ remain $-,+$ when we reverse the factors, and all
other signs change. Since every admissible matching contains the
shaded chord $\{\bar3,\bar4\}$, the same admissible matchings are
compatible with $A_{12}$ and $A_{21}$.

The first two diagrams show the matchings selected by $\pi$,
with strokes at the minimizing gaps. The third shows the reflection
of the first matching across the horizontal axis, with the signs
of $A_{21}$.
\newcommand{\rsreversal}[1]{%
 \begin{tikzpicture}[x=.61cm,y=.88cm,baseline=(current bounding box.center),
                     line cap=round]
   \fill[black!9] (2.65,-1.13) rectangle (4.35,-.46);
   \rsrim{6}
   \rslowerarc{3}{4}{.52}
   \ifnum#1=1
     \rsupperarc{1}{6}{1.65}\rsupperarc{2}{5}{1.10}\rsupperarc{3}{4}{.52}
     \rslowerarc{1}{2}{.52}\rslowerarc{5}{6}{.52}
     \rsboundarymarks{6}{2,3,6}{1,3,5}{rsred}
     \foreach \x in {1.5,5.5}
       \draw[rsred,line width=1.1pt] (\x,.86)--(\x,1.14);
   \else
     \rsupperarc{1}{2}{.52}\rsupperarc{5}{6}{.52}
     \rslowerarc{2}{5}{1.10}
     \ifnum#1=2
       \rsthrough{3}{1}\rsthrough{4}{6}
       \draw[rsred,line width=1.1pt] (3.5,.86)--(3.5,1.14);
       \foreach \x in {1.5,5.5}
         \draw[rsred,line width=1.1pt] (\x,-.86)--(\x,-1.14);
     \else
       \rsupperarc{3}{4}{.52}\rslowerarc{1}{6}{1.65}
     \fi
     \rsboundarymarks{6}{1,4,5}{2,3,6}{rsred}
   \fi
 \end{tikzpicture}}
\[
 \begin{array}{@{}c@{\qquad}c@{\qquad}c@{}}
 \rsreversal{1} & \rsreversal{2} & \rsreversal{3}\\[3pt]
 \pi(A_{12})=\TL(246135) & \pi(A_{21})=\TL(412563) & \TL(415263)
 \end{array}
\]
On the left we recover the matching of Example~\ref{ex:smoothing}.

Write $Z_u=Z(\m(\overline u))$ for $u\in S_6$, where $\overline u$
is its double coset. Theorem~\ref{thm:cyclic-socle} gives
\[
 \soc(Z(\ml_1)\circ Z(\ml_2))\simeq Z_{246135},\qquad
 \soc(Z(\ml_2)\circ Z(\ml_1))\simeq Z_{412563}.
\]
The inverse of $246135$ is $415263$. As the third diagram shows,
its matching is compatible with both words. Thus $Z_{415263}$
occurs in both products by Corollary~\ref{cor:ladder-rule},
but is the socle of neither.
\end{example}

\begin{remark}
For saturated $\cM(\lambda,\mu)= \wh{\cM}(\lambda,\mu)$ put $r_\lambda=\#\{a:\lambda(a)=2\}$ and define $r_\mu$
similarly. For every $w\in\cM_{\leq2}(\lambda,\mu)$ we have
\[
 \bigl|\soc_{\lambda,\mu}^{-1}(w)\bigr|=l+1-r_\lambda-r_\mu.
\]
Indeed, among the $l+1$ regions of $\TL_{\lambda,\mu}(w)$, each forced
chord joining equal labels excludes just the region at the gap between
them. These regions are distinct, and all remaining regions give
bipartitions in $\cE(\lambda,\mu)$ by Proposition~\ref{prop:cyclic-fibres} and
Theorem~\ref{thm:cyclic-socle}.
\end{remark}

\section{Revisiting mixed RSK}\label{sec:mixed}
Let us recall the mixed-RSK construction of Fischer and the second author in \cite{F-R}. 

Fix $\lambda,\mu\in\cP_l$, $l\ge1$, and $1\le p,q\le l+1$, with
$\lambda_{l+1}=\mu_{l+1}=+\infty$. For $w\in\cM_{\leq2}(\lambda,\mu)$,
decompose it in the monoid $\cM$ as $w=w^{\ge(p,q)}+w^{\not\ge(p,q)}$ by setting
\[
 m_{a,b}(w^{\ge(p,q)})=
 \begin{cases}m_{a,b}(w)&a\ge\lambda_p,\ b\ge\mu_q,\\
 0&\text{otherwise}.\end{cases}
\]

Each piece still has at most two rows in its RSK-transform. 
Using component-wise addition, set
\begin{equation}\label{eq:mixed-rsk}
 \RSK^{p,q}_{\lambda,\mu}(w)=
 \kappa\RSK(w^{\ge(p,q)})+\kappa\RSK^\vee(w^{\not\ge(p,q)}).
\end{equation}
Thus $\RSK^{1,1}$ is ordinary RSK and $\RSK^{l+1,l+1}$ is inverted RSK,
with the padding of Section~\ref{sec:two-parts}.

\newcommand{\rsmixedgrid}[4]{%
  \begin{tikzpicture}[x=#3,y=-#3,baseline=(current bounding box.center),
                      line cap=round,line join=round]
    \fill[rsred!10] (.5,.5) rectangle (5.5,5.5);
    \fill[rsblue!13] ({#2-.5},{#1-.5}) rectangle (5.5,5.5);
    \foreach \v in {.5,1.5,2.5,3.5,4.5,5.5}{
      \draw[black!27,thin] (\v,.5)--(\v,5.5) (.5,\v)--(5.5,\v);}
    \ifnum#1>1 \draw[black!65,line width=.8pt] ({#2-.5},{#1-.5})--(5.5,{#1-.5});\fi
    \ifnum#2>1 \draw[black!65,line width=.8pt] ({#2-.5},{#1-.5})--({#2-.5},5.5);\fi
    \foreach \i in {1,...,5}{
      \node[left=1pt,font=\scriptsize] at (.5,\i) {$\i$};
      \node[above=1pt,font=\scriptsize] at (\i,.5) {$\i$};}
    \begin{scope}[line width=.88pt]
      \def\ordinaryray##1##2{\draw[rsblue] (##2,5.5)--(##2,##1)--(5.5,##1);}
      \def\invertedray##1##2{\draw[rsred] (.5,##1)--(##2,##1)--(##2,.5);}
      \def\southeastpair{%
        \draw[rsblue] (4,5.5)--(4,5)--(5,5)--(5,2)--(5.5,2);
        \filldraw[fill=white,draw=rsblue] (4.90,4.90) rectangle (5.10,5.10);}
      #4
    \end{scope}
    \foreach \i/\j in {1/3,2/5,3/1,4/2,5/4}{
      \def\dotcolour{rsblue}
      \ifnum\i<#1\relax\def\dotcolour{rsred}\fi
      \ifnum\j<#2\relax\def\dotcolour{rsred}\fi
      \fill[\dotcolour] (\j,\i) circle (2.1pt);}
  \end{tikzpicture}}

\begin{example}\label{ex:mixed}
Take $\lambda=\mu=[5]$ and $w=35124\in \cM_{\leq2}(\lambda,\mu)\cong S^{\leq2}_5$. Cut the permutation matrix
at $(2,3)$, keeping the original row and column labels in both
pieces. The blue rectangle starts at row $2$ and column $3$.
The red part consists of the whole first row and the first two
columns of the remaining rows.
\[
 \rsmixedgrid{2}{3}{.48cm}{}
 \qquad
 \begin{aligned}
  {\color{rsblue}w^{\geq(2,3)}} &\longleftrightarrow
     {\color{rsblue}\{(2,5),(5,4)\}},\\[5pt]
  {\color{rsred}w^{\not\geq(2,3)}} &\longleftrightarrow
     {\color{rsred}\{(1,3),(3,1),(4,2)\}}.
 \end{aligned}
\]
Apply ordinary RSK to the blue dots and inverted RSK to the red
dots. Adding corresponding rows gives
\newcommand{\rsmixedtab}[2]{%
 \begin{tikzpicture}[x=.46cm,y=-.46cm,baseline=(current bounding box.center)]
  \foreach \x/\y/\a in {#2}{
    \draw[draw=#1!78,fill=#1!8,thin] (\x,\y) rectangle ++(1,1);
    \node[#1,font=\small,inner sep=0pt] at ({\x+.5},{\y+.5}) {$\a$};}
 \end{tikzpicture}}
\[
 \RSK^{2,3}(w)=
 \underbrace{\left(
   \rsmixedtab{rsblue}{0/0/2,0/1/5},\,
   \rsmixedtab{rsblue}{0/0/4,0/1/5}
 \right)}_{\kappa\RSK(w^{\geq(2,3)})}
 \;+\;
 \underbrace{\left(
   \rsmixedtab{rsred}{1/0/1,0/1/3,1/1/4},\,
   \rsmixedtab{rsred}{1/0/2,0/1/1,1/1/3}
 \right)}_{\kappa\RSK^\vee(w^{\not\geq(2,3)})}
 \;=\;
 \left(\begin{matrix}
   \color{rsred}1\;\color{rsblue}2\\
   \color{rsred}3\;4\;\color{rsblue}5
 \end{matrix},\
 \begin{matrix}
   \color{rsred}2\;\color{rsblue}4\\
   \color{rsred}1\;3\;\color{rsblue}5
 \end{matrix}\right).
\]
\noindent
\begin{minipage}[c]{.28\linewidth}
 \centering
 \rsmixedgrid{2}{3}{.58cm}{%
   \southeastpair
   \invertedray{3}{1}
   \draw[rsred] (.5,4)--(2,4)--(2,1)--(3,1)--(3,.5);
   \filldraw[fill=white,draw=rsred] (1.90,.90) rectangle (2.10,1.10);
   \node[right=1pt,font=\scriptsize,rsblue] at (5.5,2) {$2$};
   \node[below=1pt,font=\scriptsize,rsblue] at (4,5.5) {$4$};}
\end{minipage}\hfill
\begin{minipage}[c]{.69\linewidth}
One can also read the summands from shadow lines
\cite[Figure~16]{F-R}. Cast a shadow to the southeast of each
blue dot and trace the northwest boundary of their union. Its
exits on the right and below give $2$ and $4$ in the first rows
of $Q$ and $P$. The square at $(5,5)$ gives the second rows.

Reverse both directions for the red dots, repeating the construction
on the dot left inside the shadow. Now the square at $(1,2)$ gives
the first rows. The exits on the left in rows $3,4$ and above in
columns $1,3$ give the second rows.
\end{minipage}
\end{example}


\begin{theorem}[Fischer--Reibnegger]\label{thm:FR-socle}
For saturated $\lambda,\mu\in\cP_l$ and $w\in\cM_{\leq2}(\lambda,\mu)$, we have
\begin{equation}\label{eq:fr-fibres}
 \soc_{\lambda,\mu}^{-1}(w)=
 \{\RSK^{p,q}_{\lambda,\mu}(w):1\le p,q\le l+1\}.
\end{equation}
When $\lambda,\mu$ are regular, there are exactly $l+1$ distinct elements in this set.
\end{theorem}
\begin{proof}
For $\lambda_l\leq\mu_1$ this is \cite[Theorem~5.5, Definition~5.10 and
Lemma~5.13]{F-R} in the regular case. With repetitions,
\cite[Remark~5.15]{F-R} gives the inclusion $\supseteq$.

If $\lambda_l=\mu_1+1$, increase all ends by one. This preserves mixed RSK
and, for genuine inputs, the matching of \cite[\S3]{F-R}, since beginnings
and ends are compared separately. Swapping matched ends commutes with
the shift, keeping empty intersections as dummies
\cite[Lemma~2.21 and Theorem~4.1]{F-R}. An input dummy forms a ladder
by itself, so the product is simple and remains so with the same index
by Corollary~\ref{cor:ladder-rule}.

With repetitions the reverse inclusion follows from the deduction of
Theorem~\ref{thm:cyclic-socle} below, which uses only $\supseteq$
in \eqref{eq:fr-fibres}.
\end{proof}


\begin{lemma}\label{lem:boundary-rows}
Let $w\in\cM_{\leq2}(\lambda,\mu)$ and $1<a\le l$ with
$\lambda_{a-1}<\lambda_a$. Write
\[
\begin{aligned}
 \kappa\RSK(w)&=((Q_1,Q_2),(P_1,P_2)),\\
 \RSK_{\lambda,\mu}^{a,1}(w)&=((Q_1^a,Q_2^a),(P_1^a,P_2^a)),\\
 \kappa\RSK(w^{\ge(a,1)})&=((Q'_1,Q'_2),(P'_1,P'_2)).
\end{aligned}
\]
Let $D\in\cD_l$ be the northern partial matching of $\TL_{\lambda,\mu}(w)$. Then
\begin{enumerate}
\item $Q'_2=\{\lambda_j:\{i,j\}\in D,\ a\le i<j\}\subseteq Q_2$.
\item $P_2\subseteq P_2^a$ as sets.
\end{enumerate}
\end{lemma}

\begin{proof}
(1) Let $D'\in\cD_{m}$ be the northern partial matching for $w^{\ge(a,1)}$ with
$m=l-a+1$. Write $Q_1^\dagger$ and $(Q'_1)^\dagger$ for the first
recording rows in $\kappa\RSK^\vee(w)$ and
$\kappa\RSK^\vee(w^{\ge(a,1)})$. 

By Corollary~\ref{cor:rsk-squares}, we have $Q^\dagger_1 = \{ \lambda_i\::\: i\in D^+\}$ and $Q'^\dagger_1 = \{ \lambda_{a+i-1}\::\: i\in D'^+\}$.

Note also that $\RSK^\vee(w)=\RSK(w^\vee)^\vee$, while $\RSK^\vee\left(w^{\geq (a,1)}\right) = \RSK((w^\vee)^{\ngeq(m+1,1)})^\vee$. It then easily follows from the insertion algorithm for the RSK transform that $Q'^\dagger_1= \{\lambda_i\in Q^\dagger_1\::\: a\leq i\}$.

Thus, $D'^+ = \{i-a+1\::\: a\leq i\in D^+\}$, or put differently,
\[
(D'^\vee)^- = (D'^+)^\vee = (D^+)^\vee\cap \{1,\ldots, m\}=(D^\vee)^-\cap \{1,\ldots, m\}\;.
\]

From equation \eqref{eq:matching-recursion} in the proof of Lemma \ref{lem:arc-tableau}, we now see that
\[
(D'^\vee)^+ = \{j\::\: \exists i,\, \{j,i\}\in D^\vee,\, j<i\leq l-a+1\}\;.
\]
Reflecting back the partial matchings, we have
\[
D'^- = \{j-a+1\::\: \exists i, \{i,j\}\in D,\; a\leq i<j\}\;.
\]

\smallskip
(2) Write $(\widehat P_1,\widehat P_2)$ for the insertion rows of
$\kappa\RSK((w^{\not\ge(a,1)})^\vee)$. By \eqref{eq:mixed-rsk},
$P_1^a=(\widehat P_2)^\vee+P'_1$. It suffices to show that
$(\widehat P_2)^\vee\subseteq P_1$ and $P'_1\subseteq P_1$.
Indeed, if $y\in P_2$ occurs once in $\mu$, these inclusions exclude
it from $P_1^a$. If it occurs twice, one copy belongs to each mixed row.

Suppose $-y\in\widehat P_2$. In the reversed, negated prefix,
some letter $-z\leq-y$ must have bumped $-y$ from the first row.
Thus there are $j<i<a$ with
$\mu_{\widetilde w(j)}=z\geq y=\mu_{\widetilde w(i)}$.
Even in case of equality, $\widetilde w(j)>\widetilde w(i)$ by
maximality of $\widetilde w$. Since $\widetilde w$ avoids $321$,
$\widetilde w(k)>\widetilde w(i)$ for every $k>i$. Again by
maximality, $\mu_{\widetilde w(k)}>y$ for all such $k$. Hence this
occurrence of $y$ remains in $P_1$.

We are left with showing that $P'_1\subseteq P_1$, which we prove by induction on $l-a$.

Set $(x,y) = (\lambda_l, \mu_{\widetilde{w}(l)})$ and decompose $w = w^\circ + e^\circ$ so that $e^\circ\in \cM((x),(y))$. Thus, $\RSK(w)$ is obtained out of the insertion algorithm of $(x,y)$ into the bitableau $\RSK(w^\circ)=( (Q^\circ_1,Q^\circ_2), (P^\circ_1, P^\circ_2))$. Since $w^{\geq (a,1)}= (w^\circ)^{\geq (a,1)}+ e^\circ$, we similarly obtain $\RSK(w^{\geq (a,1)})$ out of insertion of $(x,y)$ into $\RSK((w^\circ)^{\geq (a,1)})=( (Q^{'\circ}_1,Q^{'\circ}_2), (P^{'\circ}_1, P^{'\circ}_2))$.

By the induction hypothesis (or since $\RSK((w^\circ)^{\geq (a,1)})$ is empty, when $l-a=0$), $P^{'\circ}_1\subseteq P^{\circ}_1$ holds.

Two cases may occur in the insertion algorithm: Either $y> \max P_1^\circ$ (no bump case), or $y\leq \max P_1^\circ$ (bump case).

If a bump has not occurred, we have 
$P'_1 \subseteq P^{'\circ}_1\cup\{y\}\subseteq P^\circ_1 \cup \{y\} = P_1$.

Suppose now that a bump has occurred. 
We have $P_1 = (P^\circ_1\setminus\{z\}) \cup \{y\}$, for
\[
z= \min\{z'\in P^\circ_1\::\: y\leq z'\}\;.
\]
If $z\in P^{'\circ}_1$, then $P'_1 = (P^{'\circ}_1 \setminus\{z\})\cup \{y\}$ and the inclusion $P'_1\subseteq P_1$ follows. Otherwise, either $y\neq z$ and we still have
\[
P'_1  \subseteq   P^{'\circ}_1\cup\{y\}= P^{'\circ}_1\cup\{y\}\setminus \{z\}\subseteq P^\circ_1 \cup \{y\}\setminus\{z\} = P_1\;,
\]
or $y=z\in P^\circ_1$, and then, $P'_1  \subseteq   P^{'\circ}_1\cup\{y\}\subseteq P^\circ_1 = P_1$.
\end{proof}

Recall that $\iota_a(B)$ assigns $+1$ to the first endpoint of each chord
met clockwise after $a$. Corollary~\ref{cor:rsk-squares} gives
$\iota_0$ and $\iota_l$ for ordinary and inverted RSK, respectively.
\begin{theorem}\label{thm:mixed-boundary}
Let $\lambda,\mu\in\cP_l$ and $0\le a\le l$. The following squares commute,
assuming for $0<a<l$ that $\lambda_a<\lambda_{a+1}$ on the left
and $\mu_a<\mu_{a+1}$ on the right.
\[
 \rsmixed{\RSK^{a+1,1}_{\lambda,\mu}}{\iota_a}
 \qquad
 \rsmixed{\RSK^{1,a+1}_{\lambda,\mu}}{\iota_{-a}}
\]
\end{theorem}

\begin{proof}
The cases $a=0,l$ are Corollary~\ref{cor:rsk-squares}. Fix
$w\in\cM_{\leq2}(\lambda,\mu)$ and write $B=\TL_{\lambda,\mu}(w)=D\uplus E$
and $Y_a=\iota_a(B)$. Suppose that $0<a<l$ and $\lambda_a<\lambda_{a+1}$. Put
\[
 T_a=\RSK^{a+1,1}_{\lambda,\mu}(w)
    =((Q_1^{a+1},Q_2^{a+1}),(P_1^{a+1},P_2^{a+1})),\qquad Z_a=\alpha(T_a).
\]
Both $Y_a$ and $Z_a$ are compatible with $B$. This is immediate for $Y_a$.
For $Z_a$,  we note that all maps involved remain unchanged when shifting each $\lambda_i$ by a fixed constant. Thus, a saturated condition $\widehat{\mathcal{M}}(\lambda,\mu) = \mathcal{M}(\lambda,\mu)$ may be assumed. In this case, by Theorem \ref{thm:FR-socle} we have $\soc_{\lambda,\mu}(T_a) = w$, while Corollary \ref{cor:ladder-rule} shows that $w$ must be compatible with $T_a$.  

Therefore it suffices to show that $Y_a,Z_a$ agree on a single endpoint of each chord of the matching $B$. 


For a northern chord $\{i_0<j_0\}\in D$, we have
\begin{equation}\label{eq:north-signs}
 Z_a(j_0)=-1\quad\Longleftrightarrow\quad \lambda_{j_0}\in Q_2^{a+1}.
\end{equation}
If $a<j_0$, Lemma~\ref{lem:boundary-rows}(1) shows that this happens
exactly when $a<i_0$. This is also when $i_0$ is met before $j_0$
in the cyclic reading starting just after $a$, that is, when $Y_a(j_0)=-1$. 

If $j_0\le a$, we must have $Y_a(j_0) = -1$. Writing 
\[
(\RSK^\vee(w^{\ngeq(a+1,1)}))^\vee = \RSK((w^\vee)^{\geq(l+1-a,1)}) = ((\widehat{Q}_1, \widehat{Q}_2), (\widehat{P}_1,\widehat{P}_2))\;,
\]
Proposition \ref{prop:TL-bij} and Lemma~\ref{lem:boundary-rows}(1) imply that $\widehat{Q}_2^\vee=\{\lambda_i:\{i,j\}\in D,\ i<j\le a\}$. In particular, $\lambda_{j_0}\not\in \widehat{Q}_2^\vee$, unless $\lambda_{i_0}=\lambda_{j_0}$. Either way, $\lambda_{j_0}\in \widehat{Q}_1^\vee$. Yet, $Q^{a+1}_2\cap \{\lambda_1,\ldots,\lambda_a\} = \widehat{Q}^\vee_1$ now implies by \eqref{eq:north-signs} that $Z_a(j_0) = Y_a(j_0)$.

For $j_0\in D^0$, the same two descriptions give
$Z_a(j_0)=1$ if $j_0>a$ and $Z_a(j_0)=-1$ if $j_0\le a$.
These are the signs of $Y_a$ at the northern end of the through chord.

Finally, for $\{i_0<j_0\}\in E$, Corollary~\ref{cor:rsk-squares}
and Lemma~\ref{lem:boundary-rows}(2) give $\mu_{j_0}\in P_2\subseteq P_2^{a+1}$.
Hence $Z_a(\bar j_0)=1=Y_a(\bar j_0)$. This proves the left square.

Transposing the left square gives the right square. By
\eqref{eq:rsk-transpose} we have
$\RSK^{1,a+1}_{\mu,\lambda}(w^{-1})=T_a^t$. By Proposition~\ref{prop:TL-bij},
$\TL_{\mu,\lambda}(w^{-1})=\theta.B$. Equations \eqref{eq:transpose-sign}
and \eqref{eq:dihedral} now give
$\alpha(T_a^t)=-\theta.Y_a=\iota_{-a}(\theta.B)$, as required.
\end{proof}
\begin{example}\label{ex:boundary}
Return to $w=35124\in S^{\leq2}_5$ and $B=\TL(w)$, with $\lambda=\mu=[5]$.
\[
 \begin{array}{@{}c@{\;}c@{\;}c@{\;}c@{\;}c@{\;}l@{}}
 \rsmixedgrid{3}{1}{.37cm}{%
   \ordinaryray{3}{1}\ordinaryray{4}{2}\ordinaryray{5}{4}
   \invertedray{1}{3}\invertedray{2}{5}}
 &\xrightarrow{\ \RSK^{3,1}\ }&
 \left(\begin{matrix}\color{rsblue}3\;4\;5\\\color{rsred}1\;2\end{matrix},\
       \begin{matrix}\color{rsblue}1\;2\;4\\\color{rsred}3\;5\end{matrix}\right)
 &\xrightarrow{\ \alpha\ }&\rsflat{3,4,5,6,8}{2}&=\iota_2(B)\\[12pt]
 \rsmixedgrid{1}{3}{.37cm}{%
   \ordinaryray{1}{3}\southeastpair\invertedray{3}{1}\invertedray{4}{2}}
 &\xrightarrow{\ \RSK^{1,3}\ }&
 \left(\begin{matrix}\color{rsblue}1\;2\\\color{rsred}3\;4\;\color{rsblue}5\end{matrix},\
       \begin{matrix}\color{rsblue}3\;4\\\color{rsred}1\;2\;\color{rsblue}5\end{matrix}\right)
 &\xrightarrow{\ \alpha\ }&\rsflat{1,2,6,9,10}{8}&=\iota_{-2}(B).
 \end{array}
\]
For $a=2$, the first cut is just after $2$. The second is just before
$\bar2$.

\end{example}
\begin{proof}[Proof of Theorem~\ref{thm:cyclic-socle}]
For $T\in\cL_2(\lambda,\mu)$ put $A=\alpha(T)$ and $B=\pi(A)$. Proposition~\ref{prop:cyclic-fibres} gives $A=\iota_c(B)$ for some $c\in C_{2l}$.

By construction of $\alpha$, we know that whenever $\lambda_i = \lambda_{i+1}$, we have $A(i) = - A(i+1) = 1$, and whenever $\mu_j= \mu_{j+1}$, we have $A(\bar{j}) = -A(\overline{j+1})= -1$. It then follows from the construction of $\pi$ that $B\in \cD(\lambda,\mu)$. Thus, $w=\TL_{\lambda,\mu}^{-1}(B)$ is well-defined.

The cut cannot separate equal labels, since then we would meet
the $-$ of their chord before its $+$.
Thus Theorem~\ref{thm:mixed-boundary} and injectivity of $\alpha$
give $T=\RSK^{c+1,1}_{\lambda,\mu}(w)$ if $0\leq c\leq l$.
Otherwise write $c=-b$ in $C_{2l}$ with $0<b<l$. The cut is just
before $\bar b$, so $T=\RSK^{1,b+1}_{\lambda,\mu}(w)$.

Theorem \ref{thm:FR-socle} implies $\soc_{\lambda,\mu}(T)=w$, and the statement follows.
\end{proof}

\end{document}